\documentclass[11pt,reqno]{amsart}
\numberwithin{equation}{section}
\usepackage{amsmath,amssymb,amsthm,xcolor}
\usepackage{graphicx,float}
\usepackage{soul} 
\IfFileExists{mathrsfs.sty}{\usepackage{mathrsfs}}{\providecommand{\mathscr}[1]{\mathcal{#1}}}
\IfFileExists{natbib.sty}{\usepackage[numbers,sort&compress]{natbib}}{}
\providecommand{\Needspace}[1]{}
\allowdisplaybreaks[4]
\theoremstyle{plain}
\newtheorem{theorem}{Theorem}[section]
\newtheorem{proposition}[theorem]{Proposition}
\newtheorem{lemma}[theorem]{Lemma}

\newtheorem{maintheorem}{Theorem}
\newtheorem{maincorollary}[maintheorem]{Corollary}

\theoremstyle{definition}
\newtheorem{definition}[theorem]{Definition}

\theoremstyle{remark}
\newtheorem{remark}[theorem]{Remark}

\newcommand{\R}{\mathbb R}
\newcommand{\eps}{\varepsilon}
\newcommand{\dd}{\,\mathrm d}
\newcommand{\Span}{\operatorname{span}}
\newcommand{\SO}{\mathrm{SO}}

\begin{document}
\title[Prescribing nodal blow-up profiles for the Brezis-Nirenberg problem]{Prescribing nodal blow-up profiles for the Brezis-Nirenberg problem}

\author{S\'ergio L. N. Neves}
\address{Department of Mathematics, S\~ao Paulo State University (UNESP), Institute of Biosciences, Humanities and Exact Sciences, Rua Crist\'ov\~ao Colombo 2265, 15054-000 S\~ao Jos\'e do Rio Preto, SP, Brazil}
\email{sergio.neves@unesp.br}

\author{Angela Pistoia}
\address{Department of Basic and Applied Sciences for Engineering, Sapienza University of Rome, Via Antonio Scarpa 16, 00161 Rome, Italy}
\email{angela.pistoia@uniroma1.it}

\author{Wenjie Wang}
\address{School of Mathematics and Statistics, Central China Normal University, Wuhan 430079, China}
\email{wjwang3269@mails.ccnu.edu.cn}
\subjclass[2020]{{Primary 35J61. Secondary 35B33, 35B44, 35J20}}
\keywords{{Brezis--Nirenberg problem, sign-changing solutions, blow-up profiles, Yamabe equation, geometric nondegeneracy, Lyapunov--Schmidt reduction}}

\begin{abstract}
{We study the Brezis--Nirenberg problem
$-\Delta u=|u|^{4/(N-2)}u+\eps u$ with zero Dirichlet boundary data
in a smooth bounded domain $\Omega\subset\R^N$, $N\ge5$.
We prove that every nonzero, geometrically nondegenerate finite-energy
solution of the Yamabe equation in $\R^N$ occurs, up to a conformal
transformation, as a blow-up profile in every such domain.
The solutions concentrate at a single interior point on a scale
comparable to $\eps^{1/(N-4)}$ as $\eps\downarrow0$.

For sign-changing profiles, the leading term of the reduced energy
is constant along rotation orbits, while the remainder may vary
along them. Using the Kelvin transform of the prescribed profile,
we construct a compact region in parameter space in which every
sufficiently small $C^1$ perturbation of the leading term has an
interior critical point. We apply this result to the symmetric
one-node solution of Fern\'andez and Petean as well as to crown,
orthogonal-crown and double-crown solutions.}
\end{abstract}

\maketitle

\section{Introduction}

\subsection{Background and motivation}
Let $\Omega$ be a smooth bounded domain in $\R^N$, $N\ge3$, and let $\eps>0$.
The Brezis--Nirenberg problem
\begin{equation}\label{eq:BN-intro}
 \begin{cases}
 -\Delta u=|u|^{\frac{4}{N-2}}u+\eps u & \text{in }\Omega,\\
 u=0 & \text{on }\partial\Omega,
 \end{cases}
\end{equation}
is the basic model for the interaction between a critical nonlinearity,
the geometry of the domain and a lower-order perturbation. Since the
embedding of $H_0^1(\Omega)$ into $L^{2N/(N-2)}(\Omega)$ is not compact,
sequences with bounded energy may develop increasingly high peaks whose
mass concentrates in smaller and smaller regions. Understanding this loss
of compactness has led both to existence theorems and to a detailed
description of the possible shapes of solutions.

The foundational result of Brezis and Nirenberg \cite{BrezisNirenberg}
asserts that, for $N\ge4$, a positive solution exists for every
{  $0<\eps<\lambda_1(\Omega)$, where $\lambda_1(\Omega)$ is the first Dirichlet eigenvalue of $-\Delta$. In this range}
the linear perturbation lowers the least energy level below the threshold
at which a bubble can form, and this restores compactness for minimizing
sequences. In dimension three the situation is different, and already on
a ball positive solutions exist precisely for
$\lambda_1(\Omega)/4<\eps<\lambda_1(\Omega)$. At $\eps=0$, Pohozaev's
identity rules out nonzero solutions in star-shaped domains, whereas
Bahri and Coron \cite{BahriCoron1988} obtained positive solutions when the
domain has nontrivial topology.

As $\eps\to0$, the asymptotic behaviour of solutions with bounded energy
is described by the global compactness theorem of Struwe \cite{Struwe1984}.
If $u_n$ solves \eqref{eq:BN-intro} with $\eps=\eps_n\to0$ and
$\sup_n\|\nabla u_n\|_{L^2(\Omega)}<\infty$, then, up to a subsequence,
\begin{equation}\label{eq:struwe-intro}
 u_n=u_0+\sum_{i=1}^m\delta_{i,n}^{-\frac{N-2}{2}}
 Q_i\Bigl(\frac{\cdot-\xi_{i,n}}{\delta_{i,n}}\Bigr)+o(1)
 \qquad\text{in }D^{1,2}(\R^N),
\end{equation}
where $u_n$ and $u_0$ are extended by zero outside $\Omega$, the
bubbles satisfy the separation condition
$\delta_{i,n}/\delta_{j,n}+\delta_{j,n}/\delta_{i,n}+|\xi_{i,n}-\xi_{j,n}|^2/(\delta_{i,n}\delta_{j,n})\to\infty$ for $i\ne j$,
and $u_0$ is a (possibly zero) solution of \eqref{eq:BN-intro} with
$\eps=0$, $\delta_{i,n}\to0$, and each $Q_i$ is a nonzero finite-energy
solution of the critical equation
\begin{equation}\label{eq:Yamabe-intro}
 -\Delta Q=|Q|^{\frac{4}{N-2}}Q\quad\text{in }\R^N,\qquad
 Q\in D^{1,2}(\R^N).
\end{equation}
By the classification of Caffarelli, Gidas and Spruck \cite{CaffarelliGidasSpruck1989}, when the solutions are positive, every profile $Q_i$ is, up to
translations and dilations, the standard bubble
$U(y)=\alpha_N(1+|y|^2)^{-(N-2)/2}$, where
$\alpha_N=[N(N-2)]^{(N-2)/4}$.
{  For sign-changing sequences, the limiting equation \eqref{eq:Yamabe-intro} admits many possible nodal profiles.}
Ding \cite{Ding1986} proved that there are infinitely many of them, and
explicit constructions were given by del Pino, Musso, Pacard and Pistoia
\cite{DMPPP,DMPP2013}, by Medina, Musso and Wei
\cite{MedinaMussoWei2019}, by Fern\'andez and Petean
\cite{FernandezPetean2020}, and by Medina and Musso
\cite{MedinaMusso2021} and Li and Sun \cite{LiSun2026}, among others. This raises a natural question:
\begin{quote}
\emph{{  Which sign-changing solutions} of \eqref{eq:Yamabe-intro} actually
occur as blow-up profiles of solutions of \eqref{eq:BN-intro} as
$\eps\to0$?}
\end{quote}

A closely related question was previously raised by Premoselli
and Robert~\cite{PR} in the context of asymptotically critical
Schr\"odinger-type equations on closed Riemannian manifolds.
Their analysis reveals that the geometry of the ambient manifold
may impose obstructions to the occurrence of certain nodal
blow-up profiles. In particular, under suitable assumptions on
the potential, they showed that on products of round spheres
certain solutions of Ding, including the symmetric one-node
solution of Fern\'andez and Petean, cannot occur as profiles
of a single-bubble blow-up
(see~\cite[Corollary~1.4 and Proposition~3.4]{PR}).
This raises the question of whether similar obstructions may
arise in the Euclidean Dirichlet setting.

{ Before we state our main result, we need to recall the definition of
geometric nondegeneracy. Following Duyckaerts, Kenig and Merle \cite{DKM},
we say that a solution $Q$ of \eqref{eq:Yamabe-intro} is
\emph{geometrically nondegenerate} if every solution of the linearized
equation
\begin{equation}\label{eq:linearized-intro}
	-\Delta Z=\frac{N+2}{N-2}|Q|^{\frac{4}{N-2}}Z
	\quad\text{in }\R^N,\qquad Z\in D^{1,2}(\R^N),
\end{equation}
is a linear combination of the functions
\begin{equation}\label{eq:generators-intro}
\begin{aligned}
	&\frac{N-2}{2}Q+y\cdot\nabla Q,\\
	&\partial_{y_i}Q, && 1\le i\le N,\\
	&y_j\partial_{y_i}Q-y_i\partial_{y_j}Q, && 1\le i<j\le N,\\
	&(N-2)y_iQ+2y_i\,y\cdot\nabla Q-|y|^2\partial_{y_i}Q, && 1\le i\le N.
\end{aligned}
\end{equation}
These functions are generated,
respectively, by the invariance of \eqref{eq:Yamabe-intro} under
dilations, translations, rotations and special conformal
transformations, and they always solve \eqref{eq:linearized-intro}. Thus
$Q$ is geometrically nondegenerate precisely when the kernel of the
linearized operator at $Q$ contains only the functions arising from the
conformal invariance of the equation. They may be linearly dependent,
since $Q$ may itself be invariant under some conformal transformations.}

{We show that in every dimension $N\ge5$, every nonzero
geometrically nondegenerate solution $Q$ of \eqref{eq:Yamabe-intro}
occurs, up to a conformal transformation, as a single blow-up profile
of \eqref{eq:BN-intro} in every smooth bounded domain $\Omega\subset\R^N$.
We impose no symmetry on $\Omega$ and require neither a nondegenerate
critical point of its Robin function nor a stability assumption on the
conformal parameters of $Q$. We fix $Q$ before letting $\eps$ tend to
zero. The reduction selects a representative of its conformal orbit,
the centre of concentration and the scale.}

\subsection{Main results}\label{subsec:main-results}
Throughout we assume $N\ge5$. Given a nonzero solution $Q$ of
\eqref{eq:Yamabe-intro}, we consider its orbit under the conformal group,
$Q_{(\delta,\xi,a,R)}$ with $\delta>0$, $\xi\in\R^N$, $a\in\R^N$ and
$R\in\SO(N)$, defined in \eqref{eq:bubble-QA}. Here $\xi$ and $\delta$
are the centre and the scale, $a$ parametrizes the special conformal
transformations and $R$ is a rotation; we call $(a,R)$ the
\emph{internal parameters}. In local rotation coordinates $c$ we
write $R=\Theta_c$ and use $(a,c)$ in the computations.
{In a rotation chart centred at the identity, the functions
in \eqref{eq:generators-intro} are, up to sign, the parameter derivatives
of $Q_{(\delta,\xi,a,c)}$ at $(1,0,0,0)$. We retain the full space
$\R^N\times\SO(N)$ of internal parameters. If $Q$ is geometrically
nondegenerate, the derivatives with respect to all parameters span the
kernel of the linearized operator at every member of this family,
even when they are linearly dependent
(Lemma~\ref{lem:full-orbit-surjectivity}).}

Since $N\ge5$, $Q$ belongs to $L^2(\R^N)$ {and satisfies}
$Q(y)=(\mathcal KQ)(0)|y|^{2-N}+O(|y|^{1-N})$, where $\mathcal K$ denotes
the Kelvin transform (Lemma~\ref{lem:fixed-Q-monopole}). For internal
parameters $(a,c)$ we set
\[
 \gamma_1(a,c)=\bigl[(\mathcal KQ)(-\Theta_c a)\bigr]^2,\qquad
 \gamma_2(a,c)=\int_{\R^N}Q_{(1,0,a,c)}(y)^2\,\dd y .
\]
{On $C_+=\{(a,c):\gamma_1(a,c)>0\}$ we define}
\begin{equation}\label{eq:Gamma-intro}
 \Gamma_Q(a,c)=\frac{\gamma_2(a,c)^{(N-2)/(N-4)}}
                    {\gamma_1(a,c)^{2/(N-4)}} .
\end{equation}
{The function $\Gamma_Q$ depends only on the profile.
Once we minimize the leading term of the reduced energy with respect
to the scale, the equations for the internal parameters reduce to
$D_{(a,c)}\Gamma_Q=0$.}
The point $v=-\Theta_c a$ must avoid the zero set of the Kelvin transform,
because otherwise the leading interaction with the boundary vanishes.
 
{In terms of $v=-\Theta_c a$, we write $\widehat\gamma_i(v)=\gamma_i(a,c)$ and, wherever $\widehat\gamma_1(v)>0$, $\widehat\Gamma_Q(v)=\Gamma_Q(a,c)$. These quantities are well defined by Remark~\ref{rem:gammahat}.}

\begin{definition}\label{blowup}We say that solutions $u_\eps$ of \eqref{eq:BN-intro}
{\emph{blow up at a single interior point with profile $Q$}} if there
are centres $\xi_\eps$ in a compact subset of $\Omega$, scales
$\delta_\eps\to0$   {and internal parameters $(a_\eps,\Theta_{c_\eps})$ in a fixed compact subset of $\R^N\times\SO(N)$}  
 such that
\[
 \delta_\eps^{(N-2)/2}u_\eps(\xi_\eps+\delta_\eps y)
 -Q_{(1,0,a_\eps,c_\eps)}(y)\longrightarrow0
 \quad\text{in }D^{1,2}(\R^N).
\]
{Here $u_\eps$ is extended by zero outside $\Omega$ before rescaling.}
\end{definition}

{The centre in Definition~\ref{blowup} may depend on $\eps$.
Along a subsequence of any sequence $\eps\to0$, we have
\[
 \xi_\eps\to\xi_0\in\Omega,\qquad
 (a_\eps,\Theta_{c_\eps})\to(a_0,\Theta_0)\in\R^N\times\SO(N).
\]
By continuity of the conformal action in $D^{1,2}(\R^N)$, the rescaled
solutions then converge to the fixed representative $Q_{(1,0,a_0,\Theta_0)}$.}

Our main result is the following.

\begin{maintheorem}\label{thm:intro-general}
Let $N\ge5$ and let $Q\in D^{1,2}(\R^N)\setminus\{0\}$ be a geometrically
nondegenerate solution of \eqref{eq:Yamabe-intro}. For every smooth
bounded domain $\Omega\subset\R^N$ there exists $\eps_0>0$ such that, for
all $0<\eps<\eps_0$, problem \eqref{eq:BN-intro} has a solution
$u_\eps$ which blows up at a single interior point with profile $Q$ in the sense of Definition~\ref{blowup}, with $\delta_\eps\asymp\eps^{1/(N-4)}$.
\end{maintheorem}

{Here $\asymp$ means that there are constants $0<d_-<d_+$,
independent of $\eps$, such that
\[
 d_-\le d_\eps:=\frac{\delta_\eps}{\eps^{1/(N-4)}}\le d_+.
\]}
Theorem~\ref{thm:intro-general} is proved in
Section~\ref{sec:general-existence}. The nonnegative and nonpositive
cases reduce, by the classification of positive entire solutions, to
the classical single-bubble construction.

{We give four applications to families of nodal solutions of
\eqref{eq:Yamabe-intro}. In each case, once geometric nondegeneracy is
known, Theorem~\ref{thm:intro-general} applies directly. No separate
analysis of $\Gamma_Q$ is needed for any of these families.}

The first family is given by the symmetric one-node solution in the
class of low-energy nodal solutions studied by Fern\'andez and Petean
\cite{FernandezPetean2020}. It exists in odd dimensions $N=2k-1$, is
invariant under $O(k)\times O(k-1)$ and under the Kelvin transform, and
has exactly two nodal domains; its nodal set is the stereographic image of
the hypersurface $S^{k-1}(1/\sqrt2)\times S^{k-1}(1/\sqrt2)$ of $S^N$.
For sufficiently large $k$, its geometric nondegeneracy was proved by   Neves and Pistoia \cite{NevesPistoia2026}.

\begin{figure}[H]
\centering
\includegraphics{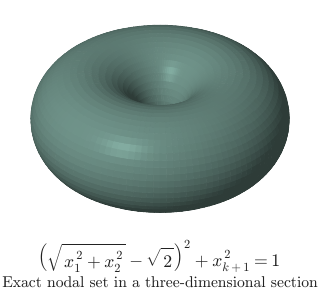}
\caption{Exact three-dimensional section of the nodal set of the symmetric
one-node Fern\'andez--Petean profile. Only $x_1,x_2,x_{k+1}$ vary;
the section is a torus with major radius $\sqrt2$ and minor radius $1$.}
\label{fig:petean-profile}
\end{figure}

\begin{maincorollary}\label{thm:intro-petean}
Let $N=2k-1$, with $k$ sufficiently large for the nondegeneracy theorem
of Neves and Pistoia \cite{NevesPistoia2026}. For every smooth bounded domain
$\Omega\subset\R^N$ there exists $\eps_0>0$ such that, for every
$0<\eps<\eps_0$, problem \eqref{eq:BN-intro} has a sign-changing solution
concentrating at a single interior point with the symmetric one-node
Fern\'andez--Petean profile.
\end{maincorollary}

The second family consists of the crown solutions $Q_k$ constructed by
del Pino, Musso, Pacard and Pistoia \cite{DMPPP}: a positive central
bubble surrounded by $k$ negative bubbles placed at the vertices of a
regular polygon. By the nondegeneracy theorem of Musso and Wei
\cite{MWnondeg}, there is an unbounded set $\mathscr K_N$ of indices for
which $Q_k$ is geometrically nondegenerate (see
Section~\ref{subsec:crown-block}).

\begin{figure}[H]
\centering
\includegraphics{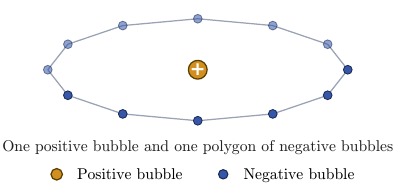}
\caption{The crown configuration: a positive central bubble (gold)
and negative bubbles (blue) at the vertices of a regular polygon.}
\label{fig:crown-profile}
\end{figure}

\begin{maincorollary}\label{thm:intro-profile}
Let $N\ge5$ and let $\Omega\subset\R^N$ be a smooth bounded domain. For
each sufficiently large $k\in\mathscr K_N$ there exists $\eps_k>0$ such
that, for every $0<\eps<\eps_k$, problem \eqref{eq:BN-intro} has a
sign-changing solution concentrating at a single interior point with
profile $Q_k$.
\end{maincorollary}

A third family consists of the profiles constructed by Medina, Musso
and Wei \cite{MedinaMussoWei2019}, by placing negative bubbles at the
vertices of two regular polygons in orthogonal coordinate planes
around a positive central bubble. Their nondegeneracy theorem supplies
a sequence of geometrically nondegenerate nodal profiles of arbitrarily
large energy in every dimension $N\ge4$. For each $N\ge5$, denote a
sequence of these profiles, normalized to solve \eqref{eq:Yamabe-intro},
by $(R_j)_{j\ge1}$.

\begin{figure}[H]
\centering
\includegraphics{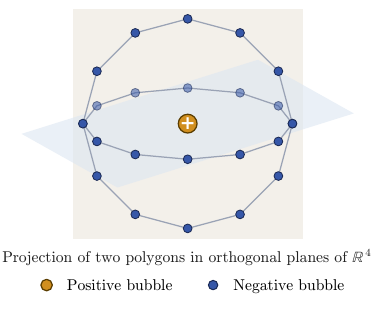}
\caption{The orthogonal-crowns configuration: a positive central bubble (gold) and negative bubbles
(blue) on two polygons in orthogonal planes of $\mathbb R^4$.
}
\label{fig:orthogonal-profile}
\end{figure}

\begin{maincorollary}\label{thm:intro-mmw}
Let $N\ge5$ and let $\Omega\subset\R^N$ be a smooth bounded domain.
For each fixed $j$, there exists $\eps_j>0$ such that, for every
$0<\eps<\eps_j$, problem \eqref{eq:BN-intro} has a sign-changing solution
concentrating at a single interior point with profile $R_j$.
\end{maincorollary}

Finally, we consider the double-crown solutions, consisting of a central
positive bubble and two rings of $k$ negative bubbles each. The aligned
configuration was constructed by Medina and Musso \cite{MedinaMusso2021}.
Li and Sun \cite{LiSun2026} recovered this configuration up to conformal
transformations and constructed the staggered configuration. Very recently, Liu and Sun \cite[Theorem~1.2]{LiuSun2026}
proved that both configurations are geometrically nondegenerate in every
dimension $N\ge4$ and for all sufficiently large $k$, with a {kernel} of dimension $4N-2$. Denote the corresponding profiles, normalized
to solve \eqref{eq:Yamabe-intro}, by $Q_{k}^{(t)}$, $t\in\{0,1\}$, where
$t=0$ and $t=1$ refer to the aligned and staggered configurations,
respectively (see Section~\ref{subsec:double-crown}).

\begin{figure}[H]
\centering
\includegraphics{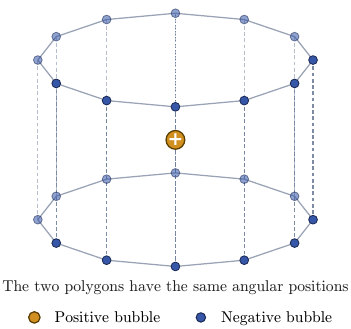}
\qquad\includegraphics{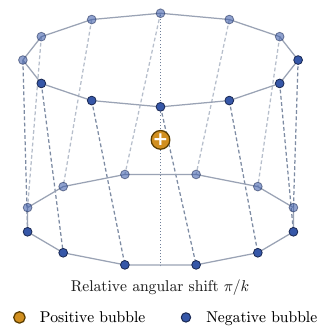}
\caption{Aligned (left) and staggered (right) double-crown configurations.
Gold and blue markers indicate the centres of positive and negative
bubbles. Dashed segments join corresponding vertices: they are vertical
in the aligned case and inclined in the staggered case, whose relative
angular shift is $\pi/k$. }
\label{fig:double-crown-profiles}
\end{figure}

\begin{maincorollary}\label{cor:intro-double-crown}
Let $N\ge5$ and let $\Omega\subset\R^N$ be a smooth bounded domain.
For each sufficiently large $k$ and each $t\in\{0,1\}$, there exists
$\eps_{k,t}>0$ such that, for every $0<\eps<\eps_{k,t}$, problem
\eqref{eq:BN-intro} has a sign-changing solution concentrating at a
single interior point with profile $Q_k^{(t)}$.
\end{maincorollary}

\subsection{Strategy of the proof}
We look for solutions of the form $u=PQ_A+\phi_A$, where
$A=(d,\xi,a,c)$, the scale is $\delta=d\eps^{1/(N-4)}$, $P$ is the
Dirichlet projection onto $H^1_0(\Omega)$, and $\phi_A$ is orthogonal to
the projected kernel. Geometric nondegeneracy allows us to solve the
auxiliary equation for $\phi_A$ uniformly on compact parameter sets, even
though the parameter derivatives of $Q_A$ may be linearly dependent. {Let $G$ be the Dirichlet Green function of $-\Delta$ in $\Omega$.
We write
\[
 G(x,\xi)=b_N|x-\xi|^{2-N}-H(x,\xi),\qquad
 b_N=\frac{1}{(N-2)|S^{N-1}|},
\]
and denote by $\tau(\xi)=H(\xi,\xi)$ the Robin function of $\Omega$.}
The reduced energy has the expansion
\[
 \widetilde J_\eps(A)
 =E(Q)+\eps^{\frac{N-2}{N-4}}\bigl[I(A)+o(1)\bigr],
 \qquad
 I(d,\xi,a,c)
 =\beta_N\tau(\xi)\gamma_1(a,c)d^{N-2}-\frac12\gamma_2(a,c)d^2,
\]
in $C^1$ on compact parameter sets, where $\beta_N>0$ is a dimensional
constant. On $C_+$, the unique critical scale is a minimum and is
given by
\[
 d_*(\xi,a,c)=\left[
 \frac{\gamma_2(a,c)}{(N-2)\beta_N\tau(\xi)\gamma_1(a,c)}
 \right]^{1/(N-4)}.
\]
Substituting this value gives
\[
 \min_{d>0}I(d,\xi,a,c)=-C_N\,\frac{\Gamma_Q(a,c)}{\tau(\xi)^{2/(N-4)}},
 \qquad C_N>0 .
\]

Thus the limiting reduced energy separates the domain, which enters only
through $\tau$, from the profile, which enters only through $\Gamma_Q$. In particular,
the critical-point equations for the leading term reduce to
\[
 d=d_*(\xi,a,c),\qquad \nabla\tau(\xi)=0,\qquad
 D_{(a,c)}\Gamma_Q(a,c)=0.
\]

{For the solutions we construct when $Q$ changes sign, these
equations characterize the limiting parameters in the following sense.
After passing to a further subsequence, $d_\eps\to d_0>0$.
Choose local coordinates near $\Theta_0=\Theta_{c_0}$. Since the
parameters lie in a fixed compact subset of
$(0,\infty)\times\Omega\times C_+$, the $C^1$ expansion above and
the criticality of $\widetilde J_\eps$ at the selected parameters give
$DI(d_0,\xi_0,a_0,c_0)=0$. Hence
\[
 \nabla\tau(\xi_0)=0,\qquad D_{(a,c)}\Gamma_Q(a_0,c_0)=0,\qquad
 d_0=d_*(\xi_0,a_0,c_0).
\]}

{ The difficulty is to pass from a critical point of the leading term $I$
to one of the reduced energy $\widetilde J_\eps$. Since $I$ depends on
$(a,c)$ only through $v=-\Theta_c a$, each solution of the leading
critical-point equations gives an entire rotation orbit of critical points.
The remainder may vary along this orbit, even with $v$ fixed.

Even an orbit of minima can disappear under perturbation. For example,
the line $x=0$ consists of global minima of $f(x,y)=x^2$, yet
$f_\eps(x,y)=x^2+\eps y$ has no critical point for $\eps\ne0$, although
$f_\eps\to f$ in $C^1$ on compact sets. This orbit is noncompact. For a
{  compact orbit of minima, suppose that a compact neighborhood has strictly higher energy on its boundary than on the orbit. Every sufficiently small continuous perturbation in the uniform norm then attains a minimum in the interior of that neighborhood.}

In our problem the rotation orbit is compact, but the critical points
sought for a nodal profile are of saddle type. Indeed, $I$ has a minimum
in $d$, whereas the formula for $\min_{d>0} I$ shows that, at fixed
$\xi$, minimizing $\widehat\Gamma_Q(v)$ maximizes the energy after the
scale has been chosen. We therefore seek a region containing the orbit
in which at least one critical point persists under small $C^1$
perturbations.}

We first
prove that the full parameter derivative map is surjective, and that
surjectivity suffices to recover the original equation from a reduced
critical point. We then build a block in the parameter space,
made of a regular sublevel of the Robin function, of a compact set $\mathcal V$ of internal parameters, and of a small interval around the optimal scale. The
negative gradient of $I$ enters the block through all its faces except
the one lying over $\partial\mathcal V$, through which it exits. This
configuration persists under small $C^1$ perturbations and, by a
retraction argument in the spirit of the index theory of Conley \cite{Conley},
forces a critical point of the reduced energy in the block.

For a nodal profile the necessary block exists automatically. Indeed,
if $Q(0)\ne0$, then {$\mathcal KQ$} has a bounded nodal domain of sign opposite to
$Q(0)$. On approaching its boundary, {$\widehat\Gamma_Q$} diverges to infinity.
If $Q(0)=0$, then $|(\mathcal KQ)(v)|=O(|v|^{1-N})$ while
$\widehat\gamma_2(v)\ge c|v|^{-4}$ at infinity, so that {$\widehat\Gamma_Q$} also diverges
at infinity. {  A regular sublevel compactly contained in the chosen nodal domain gives the required outward derivative. Its product with $\SO(N)$ describes the internal parameter domain $\mathcal V$ in the coordinates $(v,\Theta)$.} {This verifies the boundary hypothesis of Proposition~\ref{prop:product-Conley} for every nodal profile.} For a profile of one sign, translations and dilations already
span the {kernel}, and the internal family can be taken to be a
single point.

\begin{remark}
We are currently investigating whether one can prescribe a nodal profile at each of several distinct concentration points for the Brezis–Nirenberg problem. In this setting, the interaction terms in the reduced energy couple the centres, scales and conformal parameters of the different profiles through the Green function of $\Omega$. Finding a critical point of the resulting functional therefore requires further analysis.
\end{remark}

 \subsection{Related literature} For the Brezis--Nirenberg problem, the concentration of positive
solutions is well understood. Rey \cite{Rey1990} showed that single-peak solutions concentrate at
critical points of the Robin function $\tau$ and that for
$N\ge5$ the concentration scale is $\eps^{1/(N-4)}$. Related localization
results for the slightly subcritical problem were established by Han
\cite{Han1991}. Solutions with several peaks, whose centres and scales
are selected by a reduced energy involving $\tau$ and the Green function,
have also been constructed in critical and nearly critical problems;
see, for instance, Bahri, Li and Rey \cite{BahriLiRey1995} and Musso and Pistoia \cite{MussoPistoia2002}. A fine description
of the blow-up of positive solutions with several concentration points,
including the location of the blow-up points and the leading-order
concentration rates, has been obtained by K\"onig and Laurain
\cite{KonigLaurain2024} in dimensions $N\ge4$, and the construction of
bubbling solutions in general bounded domains in low dimensions has
recently been addressed by Li, Vaira, Wei and Wu \cite{LiVairaWeiWu2025,LiVairaWeiWu2026}.

Sign-changing solutions are much less understood. Variational methods
give existence and multiplicity: Cerami, Solimini and Struwe
\cite{CeramiSoliminiStruwe1986} proved existence for $N\ge6$ and
$0<\eps<\lambda_1(\Omega)$, Devillanova and Solimini
\cite{DevillanovaSolimini2002} obtained infinitely many solutions for
$N\ge7$ and every $\eps>0$, and Schechter and Zou
\cite{SchechterZou2010} proved that infinitely many of them change sign.
Their blow-up behaviour depends strongly on the dimension and on the
parameter regime. Atkinson,
Brezis and Peletier \cite{AtkinsonBrezisPeletier1990} showed that, on a
ball and for $N=4,5,6$, there are no radial sign-changing solutions when
$\eps$ is small; nodal radial solutions in the ball, for which the
dependence on the dimension is particularly evident, have been studied
by Amadori, Gladiali, Grossi, Pistoia and Vaira \cite{AmadoriGladialiGrossiPistoiaVaira2021} and by Pistoia and Vaira \cite{PistoiaVaira2022}. Ben Ayed, El Mehdi and Pacella
\cite{BenAyedElMehdiPacella2006AIHP,BenAyedElMehdiPacella2006JDE}
analysed the blow-up of low-energy sign-changing solutions. {  Several concentration patterns occur in critical and nearly critical problems.}
Bartsch, Micheletti and Pistoia \cite{BartschMichelettiPistoia2006} constructed
{  solutions of the slightly subcritical problem with a positive and a negative peak at two distinct points,}
and Micheletti and Pistoia \cite{MichelettiPistoia2004} studied more general
configurations of positive and negative peaks at distinct points.
Iacopetti and Vaira \cite{IacopettiVaira2016} constructed towers of bubbles
with alternating signs in symmetric domains for $N\ge7$, and Premoselli
\cite{Premoselli2022} constructed towers with an arbitrary number of bubbles
near nondegenerate critical points of the Robin function.
In symmetric domains in dimensions $N=4,5$, Iacopetti and Vaira
\cite{IacopettiVaira2018} found solutions whose positive part concentrates
while the negative part vanishes as $\eps\to\lambda_1(\Omega)$.
Musso, Rocci and Vaira \cite{MussoRocciVaira2024} constructed clusters
of negative bubbles approaching a boundary point in the presence of a
nondegenerate positive solution of the limiting problem.
{  In dimension four, Pistoia, Rago and Vaira \cite{PistoiaRagoVaira2026four}
constructed several configurations of peaks at distinct points, including
regular polygons with alternating signs. In dimensions $N\ge5$, Pistoia,
Rago and Vaira \cite{PistoiaRagoVaira2026} studied a positive central peak
surrounded by a ring of negative peaks in the ball. Rago \cite{Rago2026}
constructed alternating polygons in an annulus and two polygons of opposite
signs in orthogonal planes in the ball. In these constructions each
individual bubble has profile $U$ or $-U$.}

Genuinely nodal entire solutions have been used as building blocks in
perturbative constructions for several critical problems: by Musso and
Wei \cite{MW} for the supercritical Bahri--Coron problem, by Deng, Musso
and Wei \cite{DengMussoWei2019} for scalar-curvature-type equations, and
by Deng and Musso \cite{DengMusso2021} for Coron's problem in domains
with a small hole. All these constructions rely on the crown solutions of
del Pino, Musso, Pacard and Pistoia \cite{DMPPP} and on their nondegeneracy, proved by Musso and Wei
\cite{MWnondeg}. {  For the three-dimensional Brezis--Nirenberg problem, Sun, Wei and Yang} \cite{SunWeiYang2025ball} obtained infinitely many
{  nonradial sign-changing solutions on the ball for every $\eps>0$, using crown profiles of large index and answering a question of Brezis.} For small values of
the parameter, Sun, Wei and Yang \cite{SunWeiYang2025three} also obtained
infinitely many sign-changing solutions in domains that are symmetric with
respect to a hyperplane and satisfy suitable conditions on the regular
part of the Green function at a critical point of the Robin function.

The paper is organized as follows.
Section~\ref{sec:approximation} introduces the conformal profiles and
establishes the projection and energy expansions.
Section~\ref{sec:reduction} carries out the finite-dimensional reduction.
Section~\ref{sec:general-existence} {proves persistence on a compact block, constructs the internal parameter domain and proves}
Theorem~\ref{thm:intro-general}.
Section~\ref{sec:applications} gives the four applications. The
appendices contain the differentiable projection estimates and the
weighted estimates used in the reduction.

\section{Yamabe profiles and projected energy}
\label{sec:approximation}

In this section, we establish the basic properties of
the conformal family associated with a finite-energy
solution $Q$ of the Yamabe equation and derive the
expansions of its Dirichlet projection and the
corresponding Brezis--Nirenberg energy.
\subsection{The conformal family and its properties}
\label{subsec:conformal-completion}

Throughout the paper, we assume $N\geq 5$ and set
\[
p=\frac{N+2}{N-2},\qquad
2^*=\frac{2N}{N-2},\qquad
f(t)=|t|^{p-1}t.
\]
Let $Q\in D^{1,2}(\R^N)\setminus\{0\}$ be a fixed solution
of \eqref{eq:Yamabe-intro}. Following
\cite[(3.3)]{DKM}, we introduce the conformal family
associated with $Q$. Let $A=(\delta,\xi,a,c)$, where $\delta>0$,
$\xi,a\in\R^N$, and $c=(c_{ij})_{1\leq i<j\leq N}$
denotes local coordinates on $\SO(N)$. In a neighborhood
of $\Theta_*\in\SO(N)$, we write
\[
\Theta_c=\Theta_*\exp(C(c)),
\]
where $c$ varies in a neighborhood of the origin in
$\R^{N(N-1)/2}$ and $C(c)$ is the skew-symmetric matrix
with $C(c)_{ij}=c_{ij}$ for $i<j$.
For each $A$, define
\begin{equation}\label{eq:bubble-QA}
	Q_A(x)=\frac{1}{[\delta\,\omega_a(y)]^{\frac{N-2}{2}}}
	Q\!\left(\Theta_c\frac{y-a|y|^2}{\omega_a(y)}\right),
	\quad
	\omega_a(y)=1-2a\cdot y+|a|^2|y|^2,
	\quad
	y=\frac{x-\xi}{\delta}.
\end{equation}
For $a\neq 0$, $Q_A$ is extended by continuity at
$x=\xi+\delta a/|a|^2$.
By conformal invariance, $Q_A$ solves
\eqref{eq:Yamabe-intro} for every $A$, and
$Q_{(1,0,0,0)}=Q$ when $\Theta_*=I$.
Setting $W_{a,c}:=Q_{(1,0,a,c)}$, we have
\[
Q_A(x)=\delta^{-\frac{N-2}{2}}
W_{a,c}\left(\frac{x-\xi}{\delta}\right).
\]
Thus, for fixed $a,c$, $\xi$ and $\delta$ are respectively
the concentration point and the concentration scale
as $\delta\to 0$.
For the subsequent decay estimates, we recall the
Kelvin transform of $Q$:
\[
(\mathcal KQ)(y)=|y|^{2-N}Q\left(\frac{y}{|y|^2}\right),
\qquad y\neq 0.
\]

\begin{lemma}
	\label{lem:fixed-Q-monopole}
	The Kelvin transform $\mathcal KQ$ extends across the origin and
	\[
	Q,\mathcal KQ\in C^{3,\sigma}_{\rm loc}(\R^N)
	\quad\text{for every }0<\sigma<\min\{1,p-1\}.
	\]
	As $|y|\to\infty$, we have
	\begin{equation}\label{eq:individual-far-field}
		Q(y)=(\mathcal KQ)(0)|y|^{2-N}
		+\mathcal O(|y|^{1-N}).
	\end{equation}
	Moreover, there exists a constant $C_Q>0$ such that
	\[
	|D_y^\beta Q(y)|
	\leq \frac{C_Q}{(1+|y|^2)^{\frac{N-2+|\beta|}{2}}},
	\qquad y\in\R^N,\quad |\beta|\leq 3.
	\]
	In particular,
	\[
	Q\in L^2(\R^N),\qquad
	\int_{\R^N}|y|\,|f(Q(y))|\,\dd y<\infty.
	\]
	The following identities also hold:
	\begin{equation}\label{eq:monopole}
		\int_{\R^N}f(Q)\,\dd y=b_N^{-1}(\mathcal KQ)(0),
		\qquad b_N:=\frac{1}{(N-2)|S^{N-1}|},
	\end{equation}
	and
	\[
	\int_{\R^N}|\nabla Q|^2\,\dd y
	=\int_{\R^N}|Q|^{p+1}\,\dd y.
	\]
\end{lemma}
\begin{proof}
By the conformal invariance of \eqref{eq:Yamabe-intro}
and the removability of the singularity at the origin
(see \cite[Lemma~2.1]{Premoselli2024Profile}),
$\mathcal KQ$ is also a solution of
\eqref{eq:Yamabe-intro} in $D^{1,2}(\R^N)$.
Let $\phi\in\{Q,\mathcal KQ\}$. By the Sobolev embedding,
$|\phi|^{p-1}\in L^{N/2}(\R^N)$. Hence the Brezis--Kato
theorem implies that $\phi\in L^q_{\mathrm{loc}}(\R^N)$
for every $1<q<\infty$.
Since $f(\phi)\in L^q_{\mathrm{loc}}(\R^N)$ for every
$1<q<\infty$, interior elliptic estimates and Sobolev
embedding yield
\[
\phi\in W^{2,q}_{\mathrm{loc}}(\R^N)
\cap C^{1,\alpha}_{\mathrm{loc}}(\R^N)
\quad\text{for all }1<q<\infty,\quad 0<\alpha<1.
\]
Noting that $f'(t)=p|t|^{p-1}$, we obtain
$f(\phi)\in C^{1,\sigma}_{\mathrm{loc}}(\R^N)$
for every $0<\sigma<\min\{1,p-1\}$.
The asserted regularity then follows from interior
Schauder estimates.

By the definition of the Kelvin transform, we have
\[
Q(y)-(\mathcal KQ)(0)|y|^{2-N}
=|y|^{2-N}\left[
(\mathcal KQ)\left(\frac{y}{|y|^2}\right)
-(\mathcal KQ)(0)\right].
\]
Since $\mathcal KQ\in C^3(\overline{B_1})$, a direct
computation gives
\[
\left|D_y^\beta
\left[Q(y)-(\mathcal KQ)(0)|y|^{2-N}\right]\right|
\leq C_Q|y|^{1-N-|\beta|},
\qquad |y|\geq1,\quad |\beta|\leq3.
\]
This proves \eqref{eq:individual-far-field} and, together
with the local regularity of $Q$, the asserted decay estimates.
In particular, as $|y|\to\infty$,
\[
Q(y)=O(|y|^{2-N}),\qquad
f(Q(y))=O(|y|^{-N-2}).
\]
Since $N\geq5$, we have
\[
Q\in L^2(\R^N),\qquad
(1+|y|)f(Q)\in L^1(\R^N).
\]
Moreover, on $\partial B_r$,
\[
\partial_\nu Q
=(2-N)(\mathcal KQ)(0)r^{1-N}+O(r^{-N}).
\]
Thus, integrating \eqref{eq:Yamabe-intro} over $B_r$
and letting $r\to\infty$, we obtain
\[
\int_{\R^N}f(Q)\,\dd y
=-\lim_{r\to\infty}
\int_{\partial B_r}\partial_\nu Q\,\dd S
=b_N^{-1}(\mathcal KQ)(0),
\]
which proves \eqref{eq:monopole}.
Finally, testing \eqref{eq:Yamabe-intro} with $Q$
yields
\[
\int_{\R^N}|\nabla Q|^2\,\dd y
=\int_{\R^N}|Q|^{p+1}\,\dd y.
\]
\end{proof}

Let $E:D^{1,2}(\R^N)\to\R$ be the energy functional
associated with \eqref{eq:Yamabe-intro}, namely,
\begin{equation}\label{Energia}
	E(u):=\frac12\int_{\R^N}|\nabla u|^2\,\dd y
	-\frac1{p+1}\int_{\R^N}|u|^{p+1}\,\dd y.
\end{equation}
For any finite-energy solution $u$ of
\eqref{eq:Yamabe-intro}, we have
$
E(u)=\frac1N\int_{\R^N}|u|^{p+1}\,\dd y.
$
We now establish uniform estimates and some basic
properties of the conformal family $W_{a,c}$.
\begin{lemma}
	\label{lem:universal-compact-bounds}
	Let $\mathcal C$ be a nonempty compact subset of the
	domain of the local parametrization
	$(a,c)\mapsto(a,\Theta_c)$.
	Then, for all $(a,c)\in\mathcal C$ and $|y|\ge1$,
	we have
	\begin{equation}\label{eq:universal-farfield-C2}
		\begin{aligned}
		&	W_{a,c}(y)
			= (\mathcal KQ)(-\Theta_c a)|y|^{2-N}+r_{a,c}(y), \qquad
			\bigl|D_{(a,c)}^\gamma D_y^\beta r_{a,c}(y)\bigr|
			\le C_{\mathcal C}|y|^{1-N-|\beta|},
		\end{aligned}
	\end{equation}
	and, for all $(a,c)\in\mathcal C$ and $y\in\R^N$,
	\begin{equation}\label{eq:uniform-mixed-orbit-derivatives}
		\bigl|D_{(a,c)}^\gamma D_y^\beta W_{a,c}(y)\bigr|
		\le C_{\mathcal C}
		(1+|y|^2)^{-\frac{N-2+|\beta|}{2}},
	\end{equation}
	where $|\gamma|\le2$, $|\gamma|+|\beta|\le3$,
	and $C_{\mathcal C}>0$ is independent of $(a,c)$ and $y$.
In particular, the map $(a,c)\mapsto W_{a,c}$ is of
	class $C^2$ with values in
	$D^{1,2}(\R^N)\cap L^2(\R^N)$.
	Moreover, the functions
	\begin{equation}\label{eq:universal-c-B}
		\begin{aligned}
			\gamma_1(a,c)
			&=\bigl[(\mathcal KQ)(-\Theta_c a)\bigr]^2,\\
			\gamma_2(a,c)
			&=\int_{\R^N}W_{a,c}(y)^2\,\dd y
			=\int_{\R^N}
			\frac{Q(z)^2\,\dd z}
			{\bigl(1+2(\Theta_c a)\cdot z+|a|^2|z|^2\bigr)^2}
		\end{aligned}
	\end{equation}
	are of class $C^2$, with $\min\limits_{\mathcal C}\gamma_2>0$.
	Finally, we have
\begin{equation} \label{E(Q)}	
	E(W_{a,c})=E(Q).
\end{equation}
\end{lemma}
\begin{proof}
	By \eqref{eq:bubble-QA} and the definition of the Kelvin
	transform, we have
	\[
	(\mathcal KW_{a,c})(z)
	=(\mathcal KQ)(\Theta_c(z-a)),
	\]
	and hence
	\[
	W_{a,c}(y)
	=|y|^{2-N}(\mathcal KQ)
	\left(\Theta_c\left(\frac{y}{|y|^2}-a\right)\right),
	\qquad y\ne0.
	\]
	In particular,
	\[
	(\mathcal KW_{a,c})(0)
	=(\mathcal KQ)(-\Theta_c a).
	\]
	By Lemma~\ref{lem:fixed-Q-monopole}, the map
	$(a,c,z)\mapsto(\mathcal KW_{a,c})(z)$ is of class $C^3$.
	Thus, for $(a,c)\in\mathcal C$ and $|z|\le1$,
	\[
	\left|D_{(a,c)}^\gamma
	\left[(\mathcal KW_{a,c})(z)
	-(\mathcal KW_{a,c})(0)\right]\right|
	\le C_{\mathcal C}|z|,
	\qquad |\gamma|\le2.
	\]
Similarly,
	we obtain, for $|y|\ge1$,
	\[
	\left|D_{(a,c)}^\gamma D_y^\beta
	\left[
	(\mathcal KW_{a,c})\left(\frac{y}{|y|^2}\right)
	-(\mathcal KW_{a,c})(0)
	\right]\right|
	\le C_{\mathcal C}|y|^{-1-|\beta|},
	\]
	whenever $|\gamma|\le2$ and $|\gamma|+|\beta|\le3$.
	Since
	\[
	r_{a,c}(y)
	=|y|^{2-N}
	\left[
	(\mathcal KW_{a,c})\left(\frac{y}{|y|^2}\right)
	-(\mathcal KW_{a,c})(0)
	\right],
	\]
	this yields \eqref{eq:universal-farfield-C2} and hence
	\eqref{eq:uniform-mixed-orbit-derivatives} for $|y|\ge1$.
	
	On the other hand, by \eqref{eq:bubble-QA} near the
	origin and the Kelvin representation away from it,
	Lemma~\ref{lem:fixed-Q-monopole} implies that
	$(a,c,y)\mapsto W_{a,c}(y)$ is of class $C^3$.
	By compactness, \eqref{eq:uniform-mixed-orbit-derivatives}
	also holds for $|y|\le1$.
		Since $N>4$, the right-hand side of
	\eqref{eq:uniform-mixed-orbit-derivatives} belongs to
	$L^2(\R^N)$ for $|\beta|\le1$.
	Applying the dominated convergence theorem to the
	corresponding parameter difference quotients and their
	spatial gradients, we obtain that $(a,c)\mapsto W_{a,c}$
	is of class $C^2$ with values in
	$D^{1,2}(\R^N)\cap L^2(\R^N)$.
	In particular, $\gamma_2=\|W_{a,c}\|_{L^2}^2$ is of
	class $C^2$.
	The regularity of $\gamma_1$ follows directly from
	Lemma~\ref{lem:fixed-Q-monopole}.
	Moreover, since $W_{a,c}\not\equiv0$, we have
	$\gamma_2>0$ and hence $\min\limits_{\mathcal C}\gamma_2>0$
	by compactness.
	
	Finally, under the change of variables
	\[
	z=\Theta_c\frac{y-a|y|^2}{\omega_a(y)},
	\]
	we have
	\[
	\dd z=\omega_a(y)^{-N}\dd y,
	\qquad
	\omega_a(y)^{-1}
	=1+2(\Theta_c a)\cdot z+|a|^2|z|^2.
	\]
	It follows from \eqref{eq:bubble-QA} that
	\[
	\int_{\R^N}W_{a,c}(y)^2\,\dd y
	=
	\int_{\R^N}
	\frac{Q(z)^2\,\dd z}
	{\bigl(1+2(\Theta_c a)\cdot z+|a|^2|z|^2\bigr)^2},
	\]
	which gives the integral representation of $\gamma_2$
	in \eqref{eq:universal-c-B}.
	Similarly, since $p+1=2N/(N-2)$, we have
	\[
	\int_{\R^N}|W_{a,c}(y)|^{p+1}\,\dd y
	=\int_{\R^N}|Q(z)|^{p+1}\,\dd z.
	\]
	Consequently,
	\[
	E(W_{a,c})
	=\frac1N\int_{\R^N}|W_{a,c}|^{p+1}\,\dd y
	=\frac1N\int_{\R^N}|Q|^{p+1}\,\dd y
	=E(Q).
	\]
\end{proof}

\begin{remark}\label{rem:gammahat}
	By \eqref{eq:universal-c-B}, both coefficients depend on $(a,c)$ only
	through $v=-\Theta_c a$, since $|a|=|v|$. Thus we may define
	\begin{equation}\label{gammatilde}
		\widehat\gamma_i(v):=\gamma_i(a,c)
		\quad\text{for any $(a,c)$ such that $-\Theta_c a=v$},\qquad i=1,2.
	\end{equation}
	In the chart centered at the identity, the choice $(a,c)=(-v,0)$ gives
	$\widehat\gamma_i(v)=\gamma_i(-v,0)$. Lemma~\ref{lem:universal-compact-bounds}
	therefore yields $\widehat\gamma_i\in C^2(\R^N)$.
\end{remark}

{We now identify the elements of the kernel of the linearized
operator generated by the conformal action.}
Let $L_Q=-\Delta-p|Q|^{p-1}$ denote the linearized operator at $Q$
and let
\[
 \mathcal Z_Q=\{Z\in D^{1,2}(\R^N):L_QZ=0
                         \text{ in }\mathcal D'(\R^N)\}
\]
denote its kernel. Following Duyckaerts, Kenig and Merle~\cite{DKM},
we say that $Q$ is \emph{geometrically nondegenerate} if
$\mathcal Z_Q$ is spanned by the following derivatives of $Q_A$
in the rotation chart centered at the identity.
\begin{equation}\label{zeta}
\begin{aligned}
 \left.\partial_\delta Q_A\right|_{(1,0,0,0)}
   &=:Z_0(y)=   -\frac{N-2}{2}Q-y\cdot\nabla Q ,\\
 \left.\partial_{\xi_i}Q_A\right|_{(1,0,0,0)}
   &=:Z_i(y)=    -\partial_{y_i}Q\quad i=1,\dots,N,\\
 \left.\partial_{a_i}Q_A\right|_{(1,0,0,0)}
   &=:Z_{N+i}(y)=   -2y_i Z_0-|y|^2\partial_{y_i}Q\quad i=1,\dots,N,\\
 \left.\partial_{c_{ij}}Q_A\right|_{(1,0,0,0)}
   &=:Z_{ij}(y)= y_j\partial_{y_i}Q-y_i\partial_{y_j}Q \quad 1\le i<j\le N.
\end{aligned}
\end{equation}
{Lemma~\ref{lem:universal-compact-bounds} also gives the
differentiability of $A\mapsto Q_A$ in $D^{1,2}(\R^N)$. Indeed, on
compact subsets of any parameter chart, the chain rule gives
\[
 |\nabla_x Q_A(x)|+|\nabla_x\partial_{A_j}Q_A(x)|
 \le C(1+|x|)^{1-N}
\]
for every parameter $A_j$. In the scale derivative, the factor $y$
multiplying $D_y^2W_{a,c}$ is absorbed by the extra power of decay in
\eqref{eq:uniform-mixed-orbit-derivatives}. The bound is square integrable,
so dominated convergence gives $C^1$ dependence in $D^{1,2}(\R^N)$.
Differentiating the equation at $(1,0,0,0)$ therefore shows that
the functions in \eqref{zeta} belong to $\mathcal Z_Q$.

To recover a solution from a critical point of the reduced energy, we
need the parameter derivatives to span the kernel at every $Q_A$.
The following lemma shows why geometric nondegeneracy at $Q$ suffices.}

\begin{lemma}
\label{lem:full-orbit-surjectivity}
Let $Q$ be geometrically nondegenerate. On the full parameter manifold
$(0,\infty)\times\R^N\times\R^N\times\SO(N)$, the differential of
$A\mapsto Q_A$ has image $\mathcal Z_{Q_A}$ at every $A$.
\end{lemma}
\begin{proof}
{Fix $A=(\delta,\xi,a,c)$. We first show that the parameters
give local coordinates on the group of orientation-preserving conformal
maps of $\R^N\cup\{\infty\}$ near the map associated with $Q_A$.
Let $\iota(x)=x/|x|^2$, with $\iota(0)=\infty$ and $\iota(\infty)=0$,
and set
\[
 T_b(x)=\iota(\iota(x)-b),\qquad S_{\delta,\xi}(x)=(x-\xi)/\delta.
\]
Since rotations commute with inversion, the map in \eqref{eq:bubble-QA} is
\[
 g_A=\Theta_c\circ T_a\circ S_{\delta,\xi}
     =T_b\circ\Theta_c\circ S_{\delta,\xi},\qquad b=\Theta_c a.
\]
In particular, $g_A(\infty)=\iota(-b)\ne0$. For every conformal map
$g$ sufficiently close to $g_A$, we may therefore set
\[
 b(g)=-\iota(g(\infty)),\qquad F_g=T_{-b(g)}\circ g.
\]
The map $b(g)$ is smooth even when $g(\infty)=\infty$, since $\iota$
is a smooth coordinate chart at infinity. This includes the case $b=0$.
By construction $F_g$ fixes infinity, so it is a Euclidean similarity.
Writing $F_g(x)=\lambda R x+t$, we recover its parameters smoothly from
\[
 t=F_g(0),\qquad \lambda=(\det DF_g(0))^{1/N},\qquad
 R=\lambda^{-1}DF_g(0).
\]
Thus $\delta(g)=\lambda^{-1}$, $\xi(g)=-\lambda^{-1}R^{-1}t$ and
$a(g)=R^{-1}b(g)$. The rotation chart determines $c(g)$ from
$\Theta_{c(g)}=R$. These formulas give a smooth local inverse to
$A\mapsto g_A$.

We next show that the conformal action carries the entire kernel at $Q$
onto the kernel at $Q_A$. For a conformal map $g$, write
\[
 g^*u=|\det Dg|^{(N-2)/(2N)}u\circ g.
\]
This is a linear isometry of $D^{1,2}(\R^N)$ onto itself, with inverse
$(g^{-1})^*$. It also preserves the $L^{2^*}$ norm. Hence
$E(g_A^*u)=E(u)$ for every $u\in D^{1,2}(\R^N)$. Differentiating twice
at $Q$ and using $g_A^*Q=Q_A$, we obtain
\[
 E''(Q_A)[g_A^*Z,g_A^*\psi]=E''(Q)[Z,\psi]
 \qquad\text{for all }Z,\psi\in D^{1,2}(\R^N).
\]
Since $Z\in\mathcal Z_Q$ precisely when $E''(Q)[Z,\psi]=0$ for every
$\psi$, surjectivity of $g_A^*$ gives
$\mathcal Z_{Q_A}=g_A^*\mathcal Z_Q$.

Finally, let $Z$ be any of the functions in \eqref{zeta}, and let
$h(t)$ be the corresponding coordinate curve through the identity,
so that $\left.\frac{\dd}{\dd t}\right|_{t=0}h(t)^*Q=Z$.
By the local inverse constructed above, there is a smooth curve $A(t)$
with $A(0)=A$ and $g_{A(t)}=h(t)\circ g_A$ for small $|t|$. Therefore
\[
 \left.\frac{\dd}{\dd t}\right|_{t=0}Q_{A(t)}
 =\left.\frac{\dd}{\dd t}\right|_{t=0}g_A^*(h(t)^*Q)
 =g_A^*Z.
\]
By geometric nondegeneracy, these derivatives span
$g_A^*\mathcal Z_Q=\mathcal Z_{Q_A}$. Conversely, differentiating the
equation for $Q_A$ shows that every parameter derivative belongs to
$\mathcal Z_{Q_A}$. This proves the asserted equality of spaces.
Linear dependence among the generators only means that the differential
of $A\mapsto Q_A$ may have a nontrivial kernel.}
\end{proof}

\subsection{Dirichlet projection and the Brezis--Nirenberg energy}

\begin{definition}\label{def:linear-Dirichlet-projection}
The Dirichlet projection $P=P_\Omega$ maps $z\in H^1(\Omega)$ to the unique
$Pz\in H^1_0(\Omega)$ satisfying
\[
 \int_\Omega\nabla(Pz)\cdot\nabla\psi=\int_\Omega\nabla z\cdot\nabla\psi
 \qquad(\psi\in H^1_0(\Omega)).
\]
In particular,
\[
 \|\nabla Pz\|_{L^2(\Omega)}\le\|\nabla z\|_{L^2(\Omega)}.
\]
\end{definition}

For every $A=(\delta,\xi,a,c)$ the projected bubble $PQ_A$ is therefore
characterized by
\[
 -\Delta(PQ_A)=|Q_A|^{p-1}Q_A\quad\text{in }\Omega,\qquad
 PQ_A=0\quad\text{on }\partial \Omega.
\]
Thus $Q_A-PQ_A$ is the harmonic extension of $Q_A|_{\partial \Omega}$.
Write $G(x,\xi)=b_N|x-\xi|^{2-N}-H(x,\xi)$ for the
Dirichlet Green function of $\Omega$, and let $\tau(\xi)=H(\xi,\xi)$.
We set $\beta_N:=1/(2b_N^2)$ for the energy expansion below, {with $b_N$ as in \eqref{eq:monopole}}.

\begin{lemma}\label{lem:projection-expansion}
Let $\xi$ range over a compact subset of $\Omega$ and $(a,c)$ over a compact
{  subset of the domain of a local rotation parametrization, as in Lemma~\ref{lem:universal-compact-bounds}. Uniformly} on these sets as
$\delta\downarrow0$,
\[
 PQ_A(x)=Q_A(x)-\frac{\delta^{(N-2)/2}}{b_N}
                  (\mathcal KQ)(-\Theta_c a)\,H(x,\xi)+\rho_A(x).
\]
The remainder satisfies
\[
 \|\rho_A\|_\infty+\delta\|\partial_\delta \rho_A\|_\infty
 +\|\nabla_\xi \rho_A\|_\infty+\|\nabla_a \rho_A\|_\infty
 +\|\nabla_c \rho_A\|_\infty\le C\delta^{N/2},
\]
where all norms are taken on $\Omega$.
\end{lemma}
\begin{proof} The proof is inspired by the argument of Musso and Wei \cite[Lemma 3.1]{MW}.
	Set
	\[
	\rho_A(x)=PQ_A(x)-Q_A(x)
	+\frac{\delta^{(N-2)/2}}{b_N}
	(\mathcal KQ)(-\Theta_c a)H(x,\xi).
	\]
	Since $PQ_A-Q_A$ and $H(\cdot,\xi)$ are harmonic
	in $\Omega$, it follows from
	\eqref{eq:universal-farfield-C2} that
	\[
	\begin{cases}
		\Delta\rho_A=0 & \text{in }\Omega,\\[2mm]
		\displaystyle
		\rho_A(x)=-\delta^{-(N-2)/2}
		r_{a,c}\left(\frac{x-\xi}{\delta}\right)
		& \text{on }\partial\Omega.
	\end{cases}
	\]
	Since $\xi$ ranges over a compact subset of $\Omega$,
	$|x-\xi|$ is uniformly bounded away from zero on
	$\partial\Omega$. Thus, by
	\eqref{eq:universal-farfield-C2},
	\[
	\begin{aligned}
		&\|\rho_A\|_{L^\infty(\partial\Omega)}
		+\delta\|\partial_\delta\rho_A\|_{L^\infty(\partial\Omega)}
		+\|\nabla_\xi\rho_A\|_{L^\infty(\partial\Omega)}
		\\[1mm]
		&\qquad
		+\|\nabla_a\rho_A\|_{L^\infty(\partial\Omega)}
		+\|\nabla_c\rho_A\|_{L^\infty(\partial\Omega)}
		\le C\delta^{N/2}.
	\end{aligned}
	\]
	Applying the maximum principle to $\rho_A$ and its
	first parameter derivatives, which are harmonic in
	$\Omega$, we obtain the desired estimates.
\end{proof}
We now evaluate the Brezis--Nirenberg energy at the projected profile
$PQ_A$. For $u\in H^1_0(\Omega)$, this functional is given by
\[
 J_\eps(u)=\frac12\int_\Omega|\nabla u|^2
 -\frac1{p+1}\int_\Omega|u|^{p+1}-\frac\eps2\int_\Omega u^2.
\]
The proof of the following proposition is given in Appendix~\ref{app:projected-energy-C1}.
\begin{proposition}\label{prop:bare-energy-complete}
	Let $\xi$ range over a compact subset of $\Omega$
	and $(a,c)$ over a compact set $\mathcal C$ as in
	Lemma~\ref{lem:universal-compact-bounds}.
	Then, as $\delta\to0$,
	\begin{equation}\label{eq:bare-energy}
		\begin{aligned}
			J_\eps(PQ_A)=E(Q)
			+\beta_N\tau(\xi)\gamma_1(a,c)\delta^{N-2}
			-\frac{\eps\delta^2}{2}\gamma_2(a,c)+R_\eps(A),
		\end{aligned}
	\end{equation}
	where $R_\eps$ is of class $C^1$ in $A$ and satisfies
	\begin{equation}\label{eq:bare-remainder-C1}
	\begin{aligned}
		|R_\eps(A)|+\delta|\partial_\delta R_\eps(A)|
		+|\nabla_\xi R_\eps(A)|
		+|\nabla_a R_\eps(A)|+|\nabla_c R_\eps(A)|
		\le C(\delta^{N-1}+\eps\delta^{N-2}),
	\end{aligned}
	\end{equation}
	uniformly on the above compact sets and for $\eps\ge0$.
\end{proposition}

\begin{remark}
For $\eps>0$ and $(\mathcal KQ)(-\Theta_c a)\ne0$, the two leading corrections
in \eqref{eq:bare-energy}, at fixed $\xi,a,c$, have a unique positive
stationary scale given by
\begin{equation}\label{eq:scale-balance-derived}
 \delta^{N-4}
 =\frac{\eps\,\gamma_2(a,c)}{(N-2)\beta_N\tau(\xi)\gamma_1(a,c)}.
\end{equation}
 On compact parameter sets where $|(\mathcal KQ)(-\Theta_c a)|$
is bounded away from zero, \eqref{eq:scale-balance-derived} leads us
to write
\begin{equation}\label{eq:concentration-scale}
 \delta=d\,\eps^{\frac{1}{N-4}},\qquad
 d\in[d_-,d_+]\subset(0,\infty).
\end{equation}
\end{remark}

\section{Finite-dimensional reduction}
\label{sec:reduction}

Let $Q$ be a geometrically nondegenerate solution of
\eqref{eq:Yamabe-intro}. We look for a solution of
\eqref{eq:BN-intro} of the form
\begin{equation}\label{eq:scheme-ansatz}
	u=PQ_A+\phi,\qquad \phi\in H^1_0(\Omega),
\end{equation}
where, according to \eqref{eq:concentration-scale}, we set
$
\delta=d\eps^{\frac{1}{N-4}}
$
and write $A=(d,\xi,a,c)$ and
$Q_A=Q_{(\delta,\xi,a,c)}$.
Throughout this section, we assume that $d$ and $\xi$
vary in compact subsets of $(0,\infty)$ and $\Omega$,
respectively, and $(a,c)\in\mathcal C$, where
$\mathcal C$ is as in
Lemma~\ref{lem:universal-compact-bounds}.
All the estimates below are uniform with respect to $A$.

We endow $H^1_0(\Omega)$ with the scalar product
$
(u,v)=\int_\Omega\nabla u\cdot\nabla v\,\dd x
$
and the corresponding norm $\|\cdot\|$.
Let
\[
i^*:L^{q_*}(\Omega)\longrightarrow H^1_0(\Omega),
\qquad q_*=\frac{2N}{N+2},
\]
be the adjoint of the Sobolev embedding
$i:H^1_0(\Omega)\hookrightarrow L^{2^*}(\Omega)$.
Thus, $u=i^*(h)$ if and only if
\[
\begin{cases}
	-\Delta u=h & \text{in }\Omega,\\
	u=0 & \text{on }\partial\Omega.
\end{cases}
\]
By the Sobolev inequality,
\begin{equation}\label{eq:indiana-poisson-uniform}
	\|i^*(h)\|\le C\|h\|_{L^{q_*}(\Omega)}.
\end{equation}
In this notation, $PQ_A=i^*(f(Q_A))$, and
problem \eqref{eq:BN-intro} is equivalent to
\[
u=i^*(f(u)+\eps u).
\]
Substituting \eqref{eq:scheme-ansatz} into this equation,
we obtain
\begin{equation}\label{equ}
\begin{aligned}\underbrace{ \phi-i^*\!\left((f'(PQ_A)+\eps)\phi\right)}_{=:\mathcal L_{\eps,A} (\phi)}
 &=\underbrace{i^*\!\left(f(PQ_A)-f(Q_A)+\eps PQ_A\right)}_{=:\mathcal E_{\eps,A}}
  \\ &+\underbrace{i^*\!\left(f(PQ_A+\phi)-f(PQ_A)-f'(PQ_A)\phi\right)}_{=:\mathcal N_{\eps,A}(\phi)}.\end{aligned}
\end{equation}

By geometric nondegeneracy, $\mathcal Z_Q$ is spanned by the {functions}
in \eqref{zeta}. Set $\ell=\dim\mathcal Z_Q$ and choose a basis $Y_1,\dots,Y_\ell$ of
$\mathcal Z_Q$ which is orthonormal in $D^{1,2}(\R^N)$.
This basis is fixed at $Q$ and is not required to consist of the
parameter derivatives at $A$. For each $j$, let $Y_{j,A}$ be the conformal
transform of $Y_j$ given by \eqref{eq:bubble-QA}. Then
\[
 \mathcal Z_{Q_A}=\Span\{Y_{j,A}:1\le j\le\ell\}.
\]
The Dirichlet projection of each $Y_{j,A}$ satisfies
\[
 PY_{j,A}=i^*\bigl(f'(Q_A)Y_{j,A}\bigr),
\]
or, equivalently,
\[
 -\Delta(PY_{j,A})=f'(Q_A)Y_{j,A}\quad\text{in }\Omega,\qquad
 PY_{j,A}=0\quad\text{on }\partial\Omega.
\]

Let $\widetilde Y_j(\,\cdot\,;a,c)$ denote the conformal image of $Y_j$
at unit scale and zero translation, with internal parameters $(a,c)$.
Thus
\[
 Y_{j,A}(x)=\delta^{-(N-2)/2}
 \widetilde Y_j\!\left(\frac{x-\xi}{\delta};a,c\right).
\]
We suppress $(a,c)$ in the formulas below. Since each $Y_j$ is a linear combination of the generators in
\eqref{zeta}, we have $Y_j\in C^{2,\sigma}_{\rm loc}(\R^N)$ by
Lemma~\ref{lem:fixed-Q-monopole}. The same holds for $\mathcal K Y_j$.
Indeed, Kelvin conjugation commutes with rotations, reverses the
dilation generator, and interchanges translations and special
conformal transformations. For the last identity, differentiating
the Kelvin formula gives
\[
 \mathcal K(-\partial_i Q)(y)
 =(2y_i y-|y|^2 e_i)\cdot\nabla(\mathcal KQ)(y)
        +(N-2)y_i(\mathcal KQ)(y).
\]
Here $e_i$ is the $i$th coordinate vector. The reverse identity
follows from $\mathcal K^2=\mathrm{Id}$.
Thus $\mathcal K Y_j$ is a linear combination of the same first-order
expressions applied to $\mathcal KQ$.
For $|y|\ge1$, the formula
\[
 \widetilde Y_j(y)=|y|^{2-N}(\mathcal K Y_j)
             \left(\Theta_c\left(\frac{y}{|y|^2}-a\right)\right)
\]
gives the uniform bounds
\[
 |\nabla_y \widetilde Y_j|+|\nabla_y\partial_{a_i}\widetilde Y_j|
 +|\nabla_y\partial_{c_{kl}}\widetilde Y_j|\le C|y|^{1-N},
 \qquad {|D_y^2\widetilde Y_j|}\le C|y|^{-N},
\]
{for $1\le i\le N$ and $1\le k<l\le N$, where
$D_y^2\widetilde Y_j$ denotes the Hessian with respect to $y$.}
On bounded sets the
same derivatives are uniformly bounded by the local regularity of
$Y_j$ and $\mathcal K Y_j$, using \eqref{eq:bubble-QA} near $y=0$
and the Kelvin formula elsewhere. {The dependence of $Y_{j,A}$ on $\eps$ enters through
$\delta=d\eps^{1/(N-4)}$. Keeping $\eps$ fixed, we have
$\partial_d\delta=\delta/d$. Thus, with $y=(x-\xi)/\delta$,
differentiation with respect to $A=(d,\xi,a,c)$ gives}
\[
\begin{aligned}
 \partial_d Y_{j,A}&=\frac{\delta^{-(N-2)/2}}d(-\frac{N-2}{2}\widetilde Y_j-y\cdot\nabla \widetilde Y_j),
 &\partial_{\xi_i}Y_{j,A}&=-\delta^{-N/2}\partial_{y_i}\widetilde Y_j,\\
 \partial_{a_i}Y_{j,A}&=\delta^{-(N-2)/2}\partial_{a_i}\widetilde Y_j,
 &\partial_{c_{kl}}Y_{j,A}&=\delta^{-(N-2)/2}\partial_{c_{kl}}\widetilde Y_j.
\end{aligned}
\]
The gradients of the profiles on the right, with scalar factors removed,
are bounded by $C(1+|y|)^{1-N}$. Thus dominated convergence gives $C^1$
dependence in $D^{1,2}(\R^N)$ for fixed $\eps$. By scaling and the
contractivity of $P$, which commutes with parameter differentiation,
\begin{equation}\label{eq:jacobi-parameter-bound}
 \|\partial_d(PY_{j,A})\|\le C,\quad
 \|\partial_{\xi_i}(PY_{j,A})\|\le C\delta^{-1},\quad
 \|\partial_{a_i}(PY_{j,A})\|+\|\partial_{c_{kl}}(PY_{j,A})\|\le C.
\end{equation}

{  Set $K_A:=\Span\{PY_{j,A}:1\le j\le\ell\}$ and denote its}
orthogonal complement in $H^1_0(\Omega)$ by $K_A^\perp$.
Let $\Pi_A$ and $\Pi_A^\perp$ be the
orthogonal projections onto $K_A$ and $K_A^\perp$, respectively. We seek the correction $\phi$ in
$K_A^\perp$.
Equation \eqref{equ} is equivalent to the system 
\begin{equation}\label{equ1}
\Pi_A^\perp\left\{\mathcal L_{\eps,A} (\phi)-\mathcal E_{\eps,A}-\mathcal N_{\eps,A}(\phi)\right\}=0\ \text{and}\ 
\Pi_A \left\{\mathcal L_{\eps,A} (\phi)-\mathcal E_{\eps,A}-\mathcal N_{\eps,A}(\phi)\right\}=0.
\end{equation}
To solve the first equation in \eqref{equ1} for $\phi\in K_A^\perp$,
we first establish a uniform inverse estimate for the linearized
operator on this space. This estimate will allow us to obtain the
correction by a contraction argument.

\begin{proposition}\label{prop:linear-inverse}
There exist $C>0$ and
$\eps_0>0$ such that, whenever $0<\eps<\eps_0$,
the operator
\[
 S_A=\Pi_A^\perp\mathcal L_{\eps,A}\big|_{K_A^\perp}
\]
is an isomorphism onto $K_A^\perp$, and
\begin{equation}\label{eq:general-linear-inverse}
 \|\phi\|\le C\|S_A\phi\|\qquad(\phi\in K_A^\perp).
\end{equation}
All constants are uniform on the compact parameter sets under
consideration.
\end{proposition}

\begin{proof}
{  Define $T_A\phi:=\phi-i^*(f'(Q_A)\phi)$.} We use $C$ for constants independent of the
admissible parameters and $\eps$.
{Choose $r>0$ so that $B_{2r}(\xi)\subset\Omega$ for every
admissible $\xi$. Let $\chi_\xi(x)=\chi(x-\xi)$, where
$\chi\in C_c^\infty(B_{2r}(0))$ equals one on $B_r(0)$.
For $|x-\xi|\ge r$, the Kelvin representation and the gradient
estimate above give
\[
 |Y_{j,A}(x)|+|x-\xi|\,|\nabla Y_{j,A}(x)|
 \le C\delta^{(N-2)/2}|x-\xi|^{2-N}.
\]
Identifying $H_0^1(\Omega)$ with its zero extension in $D^{1,2}(\R^N)$,
we see from Definition~\ref{def:linear-Dirichlet-projection} that
$PY_{j,A}$ is the orthogonal projection of $Y_{j,A}$ onto this
subspace. Since $\chi_\xi Y_{j,A}\in H_0^1(\Omega)$, the best
approximation property yields
\[
 \|Y_{j,A}-PY_{j,A}\|_{D^{1,2}(\R^N)}
 \le \|(1-\chi_\xi)Y_{j,A}\|_{D^{1,2}(\R^N)}
 \le C\delta^{(N-2)/2},
\]
where the last estimate follows by integrating the gradient bound
outside $B_r(\xi)$ and using the bound on $Y_{j,A}$ on the support of
$\nabla\chi_\xi$. Since the conformal action preserves the Dirichlet
inner product, the functions $Y_{j,A}$ are orthonormal in
$D^{1,2}(\R^N)$. The triangle inequality now gives}
\begin{equation}\label{eq:projected-frame-independent}
 \Big\|\sum_{j=1}^{\ell}\mu_jPY_{j,A}\Big\|\ge\tfrac12|\mu|,
 \qquad \mu\in\R^\ell,
\end{equation}
for small $\delta$.
Furthermore, Lemma~\ref{lem:projection-expansion} yields
$\|PQ_A-Q_A\|_\infty\le C\delta^{(N-2)/2}$ and
\begin{equation}\label{eq:linear-potential-comparison}
 \|f'(PQ_A)-f'(Q_A)\|_{L^{N/2}(\Omega)}\le C\delta^2.
\end{equation}
Indeed, for $N\ge6$ this follows from
$|f'(s)-f'(t)|\le C|s-t|^{p-1}$ and $\frac{N-2}{2}(p-1)=2$.
For $N=5$, using
$|Q_A|+|PQ_A|\le C\delta^{3/2}(\delta+|x-\xi|)^{-3}$, we have
\[
 |f'(PQ_A)-f'(Q_A)|
 \le C\delta^2(\delta+|x-\xi|)^{-1},
 \qquad
 \|(\delta+|x-\xi|)^{-1}\|_{L^{5/2}(\Omega)}\le C,
\]
which proves the same bound.

Let $\phi\in K_A^\perp$. From
$-\Delta(PY_{j,A})=f'(Q_A)Y_{j,A}$ and
$(\phi,PY_{j,A})=0$ it follows that
\[
 \begin{aligned}
 (T_A\phi,PY_{j,A})
 &=\int_\Omega f'(Q_A)\phi(Y_{j,A}-PY_{j,A})\,\dd x,\\
 |(T_A\phi,PY_{j,A})|&\le C\delta^{(N-2)/2}\|\phi\|.
 \end{aligned}
\]
Using \eqref{eq:projected-frame-independent}, Sobolev's inequality,
and \eqref{eq:linear-potential-comparison}, we obtain
\[
 \|\Pi_AT_A\phi\|\le C\delta^{(N-2)/2}\|\phi\|,
 \qquad
 \|(T_A-\mathcal L_{\eps,A})\phi\|
 \le C(\delta^2+\eps)\|\phi\|.
\]
Consequently,
\begin{equation}\label{eq:linear-detailed-complement}
 \|T_A\phi\|\le
 \|\Pi_A^\perp\mathcal L_{\eps,A}\phi\|
 +C(\delta^{(N-2)/2}+\delta^2+\eps)\|\phi\|,
 \qquad\phi\in K_A^\perp.
\end{equation}

Suppose, by contradiction, that \eqref{eq:general-linear-inverse}
fails. Then there exist $\eps_n\to0$, admissible parameters
$A_n=(d_n,\xi_n,a_n,c_n)$, and $\phi_n\in K_{A_n}^{\perp}$
such that
\[
\|\phi_n\|=1,
\qquad
\|\Pi_{A_n}^{\perp}\mathcal L_{\eps_n,A_n}\phi_n\|=o(1).
\]
By \eqref{eq:linear-detailed-complement}, we have
$\|T_{A_n}\phi_n\|=o(1)$.
Set
\[
\delta_n=d_n\eps_n^{1/(N-4)},\qquad
\Omega_n=\frac{\Omega-\xi_n}{\delta_n},
\]
and define
\[
\widetilde\phi_n(y)
=\delta_n^{(N-2)/2}\phi_n(\xi_n+\delta_n y),
\qquad y\in\Omega_n.
\]
We extend $\widetilde\phi_n$ by zero outside $\Omega_n$.
Then $\|\widetilde\phi_n\|_{D^{1,2}(\R^N)}=1$.
Passing to a subsequence, we may assume that
\[
(a_n,c_n)\to(a_*,c_*),
\qquad
\widetilde\phi_n\rightharpoonup\widetilde\phi
\quad\text{in }D^{1,2}(\R^N),
\quad
\widetilde\phi_n\to\widetilde\phi
\quad\text{in }L^2_{\mathrm{loc}}(\R^N).
\]
{Here and below, $B_n=(1,0,a_n,c_n)$ and $B_*=(1,0,a_*,c_*)$
refer to the original parametrization in \eqref{eq:bubble-QA}, with
$\delta=1$ and $\xi=0$. In particular, $Q_{B_n}=W_{a_n,c_n}$ and
$Y_{j,B_n}=\widetilde Y_j(\cdot\,;a_n,c_n)$.} The continuity
of the conformal family gives
\[
f'(Q_{B_n})\to f'(Q_{B_*})
\quad\text{in }L^{N/2}(\R^N),
\qquad
Y_{j,B_n}\to Y_{j,B_*}
\quad\text{in }D^{1,2}(\R^N).
\]
Since $\Omega_n$ exhausts $\R^N$, rescaling the equation
$T_{A_n}\phi_n=o(1)$ and passing to the limit yield
\[
-\Delta\widetilde\phi
=f'(Q_{B_*})\widetilde\phi
\qquad\text{in }\R^N.
\]
Furthermore, for $1\leq j\leq\ell$, the orthogonality condition
$\phi_n\in K_{A_n}^{\perp}$ gives
\[
\begin{aligned}
	0
	=(\phi_n,PY_{j,A_n})
	=\int_{\R^N}
	\nabla\widetilde\phi_n\cdot\nabla Y_{j,B_n}\,\dd y
	\longrightarrow
	\int_{\R^N}
	\nabla\widetilde\phi\cdot\nabla Y_{j,B_*}\,\dd y.
\end{aligned}
\]
It follows that $\widetilde\phi$ belongs to
$\mathcal Z_{Q_{B_*}}$ and is orthogonal to this space.
Consequently, $\widetilde\phi=0$.
Testing $T_{A_n}\phi_n=o(1)$ against $\phi_n$, we obtain
\[
\begin{aligned}
	1
	=\int_{\R^N}f'(Q_{B_n})\widetilde\phi_n^2\,\dd y+o(1)
	=\int_{\R^N}f'(Q_{B_*})\widetilde\phi_n^2\,\dd y+o(1)
	=o(1),
\end{aligned}
\]
a contradiction. The last equality follows from the local
$L^2$ convergence of $\widetilde\phi_n$ to zero, the Sobolev
bound, and $f'(Q_{B_*})\in L^{N/2}(\R^N)$, by splitting the
integral into a fixed ball and its complement. Therefore,
\eqref{eq:general-linear-inverse} holds.

Finally, the operator
$\Pi_A^\perp\mathcal L_{\eps,A}|_{K_A^\perp}$ is self-adjoint.
Estimate \eqref{eq:general-linear-inverse} implies that its
kernel is trivial and its range is closed. Hence its range is
all of $K_A^\perp$, completing the proof.
\end{proof}

Next, we estimate the size of the error $\mathcal E_{\eps,A}$ defined in \eqref{equ}.
\begin{lemma}\label{lem:H1-residual}
Uniformly on compact parameter sets,
for all sufficiently small $\eps>0$,
\begin{equation}\label{eq:residual}
 \|\mathcal E_{\eps,A}\|\le C \rho(\eps),\quad \rho(\eps):=
 \begin{cases}
  \eps^{5/2}, & N=5,\\
  \eps^2|\log\eps|^{2/3}, & N=6,\\
  \eps^{(N+2)/(2(N-4))}, & N\ge7.
 \end{cases}
\end{equation}
\end{lemma}
\begin{proof}
	Set
	\[
	g_A=f(Q_A)-f(PQ_A)-\eps PQ_A.
	\]
	By \eqref{eq:uniform-mixed-orbit-derivatives} and
	Lemma~\ref{lem:projection-expansion},
	\[
	\|Q_A-PQ_A\|_\infty
	\leq C\delta^{(N-2)/2}
	\]
	and
	\[
	|Q_A(x)|+|PQ_A(x)|
	\leq C\delta^{(N-2)/2}
	(\delta+|x-\xi|)^{2-N}.
	\]
	It follows that
	\[
	\begin{aligned}
		|g_A(x)|
		\leq C\bigl[
		&\delta^{(N+2)/2}(\delta+|x-\xi|)^{-4}
		+\eps\delta^{(N-2)/2}
		(\delta+|x-\xi|)^{2-N}
		\bigr].
	\end{aligned}
	\]
	Moreover, by \eqref{eq:indiana-poisson-uniform},
	\[
	\|\mathcal E_{\eps,A}\|
	\leq C\|g_A\|_{L^{q_*}(\Omega)}.
	\]	If $N=5$, then $q_*=10/7$ and $\delta=d\eps$. Radial
	integration yields
	\[
	\left\|(\delta+|\cdot-\xi|)^{-4}\right\|_{L^{10/7}(\Omega)}
	\leq C\delta^{-1/2},
	\qquad
	\left\|(\delta+|\cdot-\xi|)^{-3}\right\|_{L^{10/7}(\Omega)}
	\leq C.
	\]
	Hence
	\[
	\|g_A\|_{L^{10/7}(\Omega)}
	\leq C\bigl(\delta^3+\eps\delta^{3/2}\bigr)
	\leq C\eps^{5/2}.
	\]	
	If $N\geq6$, then
	$\eps=d^{4-N}\delta^{N-4}$. Since
	$\delta\leq\delta+|x-\xi|$, we have
	$
	|g_A(x)|
	\leq C\delta^{(N+2)/2}(\delta+|x-\xi|)^{-4}.
	$
	Moreover,
	\[
	\left\|(\delta+|\cdot-\xi|)^{-4}\right\|_{L^{q_*}(\Omega)}
	\leq C
	\begin{cases}
		(1+|\log\delta|)^{2/3}, & N=6,\\
		1, & N\geq7.
	\end{cases}
	\]
	Using $\delta=d\eps^{1/(N-4)}$, we conclude that
	\[
	\|g_A\|_{L^{q_*}(\Omega)}
	\leq C
	\begin{cases}
		\eps^2|\log\eps|^{2/3}, & N=6,\\
		\eps^{(N+2)/(2(N-4))}, & N\geq7.
	\end{cases}
	\]
	This proves the lemma.
\end{proof}

\begin{proposition}\label{prop:nonlinear-solve}
There exists $C_1>0$ such that, for all sufficiently small $\eps>0$,
the equation
\begin{equation}\label{eq:nonlinear-projected}
 \Pi_A^\perp\bigl[\mathcal L_{\eps,A}(\phi_A)-\mathcal E_{\eps,A}
                       -\mathcal N_{\eps,A}(\phi_A)\bigr]=0
\end{equation}
has a unique solution $\phi_A\in K_A^\perp$ satisfying
\begin{equation}\label{eq:phi}
 \|\phi_A\|\le C_1\rho(\eps),
\end{equation}
where $\rho(\eps)$ is given by \eqref{eq:residual}.
For fixed $\eps$, the map $A\mapsto\phi_A$ is $C^1$ with
values in $H^1_0(\Omega)$.
 \end{proposition}
 \begin{proof}
 Let $\sigma=\min\{1,p-1\}$. For $\|\phi\|\leq1$, the Sobolev
 embedding and the uniform bound
 $\|PQ_A\|_{L^{2^*}(\Omega)}\leq C$ give
 \[
 \begin{aligned}
 	\|f'(PQ_A+\phi)-f'(PQ_A)\|_{N/2}
 	&\le C\begin{cases}
 		\|PQ_A\|_{2^*}^{p-2}\|\phi\|_{2^*}+\|\phi\|_{2^*}^{p-1},&N=5,\\
 		\|\phi\|_{2^*}^{p-1},&N\ge6,
 	\end{cases}\\[-1mm]
 	&\le C\|\phi\|^\sigma.
 \end{aligned}
 \]
 Here the first estimate follows from
 $|f'(s+t)-f'(s)|\le C(|s|^{p-2}|t|+|t|^{p-1})$ for $p>2$, and
 $|f'(s+t)-f'(s)|\le C|t|^{p-1}$ for $1<p\le2$.
 	Consequently, for $\|\phi_1\|,\|\phi_2\|\leq r\leq1$,
 	\begin{equation}\label{eq:nonlinear-Lipschitz-corrected}
 		\begin{aligned}
 			\|\mathcal N_{\eps,A}(\phi_1)
 			-\mathcal N_{\eps,A}(\phi_2)\|
 			\leq Cr^\sigma\|\phi_1-\phi_2\|,\quad
 			\|\mathcal N_{\eps,A}(\phi_1)\|
 			\leq C\|\phi_1\|^{1+\sigma}.
 		\end{aligned}
 	\end{equation}
 		By Proposition~\ref{prop:linear-inverse},
 	\eqref{eq:nonlinear-projected} is equivalent to
 	\[
 	\phi=\mathcal T_A(\phi)
 	:=
 	S_A^{-1}\Pi_A^\perp
 	\bigl[\mathcal E_{\eps,A}+\mathcal N_{\eps,A}(\phi)\bigr],
 	\qquad \phi\in K_A^\perp.
 	\]
 	Lemma~\ref{lem:H1-residual} and
 	\eqref{eq:nonlinear-Lipschitz-corrected} imply
 	\[
 	\|\mathcal T_A(\phi)\|
 	\leq C_0\rho(\eps)+Cr^{1+\sigma}, \quad
 	\|\mathcal T_A(\phi_1)-\mathcal T_A(\phi_2)\|
 	\leq Cr^\sigma\|\phi_1-\phi_2\|
 	\]
 	for $\phi,\phi_1,\phi_2\in K_A^\perp$ with
 	$\|\phi\|,\|\phi_1\|,\|\phi_2\|\leq r\leq1$.
 	Choose $C_1>4C_0$ and set $r=C_1\rho(\eps)$. For sufficiently
 	small $\eps$, $\mathcal T_A$ is a contraction on the closed
 	$r$-ball of $K_A^\perp$ and maps it into its $r/2$-ball.
 	Hence there is a unique solution $\phi_A$ in the $r$-ball, and
 	\[
 	\|\phi_A\|\leq\frac{C_1}{2}\rho(\eps).
 	\]
 	
 	We now prove the $C^1$ dependence on $A$. Since $K_A^\perp$
 	depends on $A$, we introduce the map
 	\[
 	\mathcal F(A,\phi,\lambda)
 	=
 	\left(
 	\begin{aligned}
 		&\mathcal L_{\eps,A}\phi-\mathcal E_{\eps,A}
 		-\mathcal N_{\eps,A}(\phi)
 		-\sum_{j=1}^{\ell}\lambda_jPY_{j,A},\\
 		&\bigl((\phi,PY_{j,A})\bigr)_{j=1}^{\ell}
 	\end{aligned}
 	\right),
 	\]
 	with values in the fixed space $H_0^1(\Omega)\times\R^\ell$.
 	The projected equation and $\phi_A\in K_A^\perp$ imply that
 	there is a unique $\lambda(A)\in\R^\ell$ such that
 	\begin{equation}\label{eq:full-residual-lambda-H1}
 		\mathcal L_{\eps,A}\phi_A-\mathcal E_{\eps,A}
 		-\mathcal N_{\eps,A}(\phi_A)
 		=
 		\sum_{j=1}^{\ell}\lambda_j(A)PY_{j,A},
 	\end{equation}
 	and therefore
 	\[
 	\mathcal F(A,\phi_A,\lambda(A))=0.
 	\]
 	{  To check that $\mathcal F$ is $C^1$ for fixed $\eps>0$, write its first component as
\[
 PQ_A+\phi-i^*\!\left(f(PQ_A+\phi)+\eps(PQ_A+\phi)\right)
 -\sum_{j=1}^{\ell}\lambda_jPY_{j,A}.
\]
The terms involving $f'(PQ_A)\phi$ cancel. The map $u\mapsto f(u)$ is $C^1$ from $L^{2^*}(\Omega)$ to $L^{q_*}(\Omega)$, and {the projected profile $PQ_A$ and the projected basis functions $PY_{j,A}$} are $C^1$ in $A$. This also proves the assertion when $1<p<2$.}
 		Consider
 	\[
 	\mathcal B_A(\phi,\mu)
 	=
 	\left(
 	\mathcal L_{\eps,A}\phi
 	-\sum_{j=1}^{\ell}\mu_jPY_{j,A},
 	\;
 	\bigl((\phi,PY_{j,A})\bigr)_{j=1}^{\ell}
 	\right).
 	\]
 	{By \eqref{eq:projected-frame-independent}, the smallest
eigenvalue of $G_A$ below is at least $1/4$.} The uniform invertibility of $S_A$ and of the matrix
 	\[
 	G_A=\bigl((PY_{i,A},PY_{j,A})\bigr)_{i,j=1}^{\ell}
 	\]
 	implies that $\mathcal B_A$ is invertible, with uniformly
 	bounded inverse. Indeed, writing $\phi=\phi^K+\phi^\perp$
 	with $\phi^K\in K_A$ and $\phi^\perp\in K_A^\perp$, the
 	second component determines $\phi^K$ through $G_A$, while
 	the $K_A^\perp$ projection of the first component determines
 	$\phi^\perp$ through $S_A$. The coefficients $\mu_j$ are then
 	uniquely determined by the remaining $K_A$ component.
 		Moreover,
 	\[
 	\begin{aligned}
 		&\left\|
 		D_{(\phi,\lambda)}
 		\mathcal F(A,\phi_A,\lambda(A))-\mathcal B_A
 		\right\|
 	\leq
 		C\|f'(PQ_A+\phi_A)-f'(PQ_A)\|_{L^{N/2}(\Omega)}
 		\leq C\rho(\eps)^\sigma=o(1).
 	\end{aligned}
 	\]
 	Thus $D_{(\phi,\lambda)}\mathcal F(A,\phi_A,\lambda(A))$
 	is invertible for sufficiently small $\eps$. The implicit function theorem gives a local $C^1$ solution.
 	Since
 	$
 	\|\phi_A\|\leq \frac{C_1}{2}\rho(\eps),
 	$
 	this local solution remains in the ball
 	$\|\phi\|\leq C_1\rho(\eps)$ for parameters sufficiently close
 	to $A$. By uniqueness in that ball, it coincides with the
 	solution constructed above. Hence $A\mapsto\phi_A$ is $C^1$.
 	Finally, if $Q_A=Q_{\widehat A}$, then
 	$K_A=K_{\widehat A}$ by
 	Lemma~\ref{lem:full-orbit-surjectivity}. The uniqueness
 	established above therefore gives
 	$\phi_A=\phi_{\widehat A}$.
 \end{proof}

Let $\phi_A$ be given by Proposition~\ref{prop:nonlinear-solve}.
We define the reduced functional
\[
 \widetilde J_\eps(A):=J_\eps(PQ_A+\phi_A).
\]
By Proposition~\ref{prop:nonlinear-solve},
$\widetilde J_\eps$ is of class $C^1$ with respect to
$A=(d,\xi,a,c)$ in a neighborhood of the compact parameter
sets under consideration.
For fixed $\eps>0$, set
\[
 \mathscr D_A=\{d\partial_d,\ \delta\partial_{\xi_i},
 \ \partial_{a_i},\ \partial_{c_{kl}}:
 1\le i\le N,\ 1\le k<l\le N\}.
\]
By \eqref{eq:concentration-scale}, $d\partial_d=\delta\partial_\delta$.

\begin{proposition}\label{prop:critical-iff-czero}
{For every compact set
$K\subset(0,\infty)\times\Omega\times\R^N\times\SO(N)$ there exists
$\eps_K>0$ such that, for $0<\eps<\eps_K$ and $A\in K$, the parameter $A$}
is a critical point of $\widetilde J_\eps$ if and only if
$PQ_A+\phi_A$ is a solution of \eqref{eq:BN-intro}.
\end{proposition}

\begin{proof}
By \eqref{eq:full-residual-lambda-H1}, the chain rule and
$D(\phi_A,PY_{j,A})=0$, for $D\in\mathscr D_A$ we have
\begin{equation}\label{eq:critical-first-variation}
 \begin{aligned}
 D\widetilde J_\eps(A)
 &=\sum_{j=1}^{\ell}\lambda_j(A)
       (PY_{j,A},PDQ_A+D\phi_A)\\
 &=\sum_{j=1}^{\ell}\lambda_j(A)
 \big[(PY_{j,A},PDQ_A)-(\phi_A,D(PY_{j,A}))\big].
 \end{aligned}
\end{equation}
In particular, $\lambda(A)=0$ implies that $A$ is a critical point
of $\widetilde J_\eps$, since $d,\delta>0$. Conversely, assume that
$A$ is a critical point of $\widetilde J_\eps$.
By \eqref{eq:jacobi-parameter-bound} and \eqref{eq:phi},
\[
 |(\phi_A,D(PY_{j,A}))|\le C\rho(\eps)=o(1).
\]
Hence \eqref{eq:critical-first-variation} gives
\begin{equation}\label{eq:critical-parameter-system}
 \sum_{j=1}^{\ell}\lambda_j(A)
 \big[(PY_{j,A},PDQ_A)+o(1)\big]=0,
 \qquad D\in\mathscr D_A.
\end{equation}
By Lemma~\ref{lem:full-orbit-surjectivity}, we can write
\[
 DQ_A=\sum_{k=1}^{\ell}m_{Dk}(A)Y_{k,A},
 \qquad D\in\mathscr D_A,
\]
{where $M_A=(m_{Dk}(A))_{D,k}$ has one row for each
$D\in\mathscr D_A$. By Lemma~\ref{lem:full-orbit-surjectivity},
the functions $DQ_A$ span $\mathcal Z_{Q_A}$, since the factors
$d$ and $\delta$ in $\mathscr D_A$ are positive. Thus the rows of
$M_A$ span $\R^\ell$, so $M_Av=0$ implies $v=0$.

To see why the resulting lower bound is uniform as $\eps\to0$, write
$W=W_{a,c}$. Under the isometry
$u\mapsto\delta^{(N-2)/2}u(\xi+\delta\,\cdot)$, the functions
$Y_{k,A}$ become $\widetilde Y_k(\cdot\,;a,c)$, while the normalized
derivatives $DQ_A$ become, respectively,
\[
 -\tfrac{N-2}{2}W-y\cdot\nabla W,\qquad
 -\partial_{y_i}W,\qquad \partial_{a_i}W,\qquad \partial_{c_{kl}}W.
\]
The entries of $M_A$ are the Dirichlet inner products of these
functions with the rescaled basis functions. They therefore depend
continuously on $(a,c)$ alone in each rotation chart.

Cover $K$ by finitely many compact sets $K_\nu$ contained in
coordinate charts, obtained by shrinking the chart neighborhoods
before taking a finite subcover. In each chart the continuous function
$(A,v)\mapsto |M_Av|$ is strictly positive on
$K_\nu\times S^{\ell-1}$. Taking the smallest of these finitely many
positive minima gives $c_0>0$, independent of $\eps$, such that
\[
 |M_Av|\ge c_0|v|,\qquad v\in\R^\ell,\quad A\in K.
\]}
Let $G_A=((PY_{k,A},PY_{j,A}))_{k,j=1}^{\ell}$.
By \eqref{eq:projected-frame-independent},
$v^TG_Av\ge\tfrac14|v|^2$ for all $v\in\R^\ell$.
It follows from \eqref{eq:critical-parameter-system} that
\[
 (M_AG_A+o(1))\lambda(A)=0.
\]
Consequently,
\[
 \frac{c_0}{4}|\lambda(A)|
 \le |M_AG_A\lambda(A)|\le o(1)|\lambda(A)|.
\]
Since all estimates are uniform on the compact parameter sets,
$\lambda(A)=0$ for all sufficiently small $\eps$.
The conclusion follows from \eqref{eq:full-residual-lambda-H1}.
\end{proof}

The same conclusion holds for critical points of the
restriction of $\widetilde J_\eps$ to a smooth internal family
with local lifts to the full family, provided its parameter
derivatives, together with $\partial_d Q_A$ and
$\partial_{\xi_i}Q_A$, span $\mathcal Z_{Q_A}$.
Indeed, by the chain rule, the internal derivatives in the
preceding proof are replaced by linear combinations of
$\partial_{a_i}$ and $\partial_{c_{kl}}$ with smooth coefficients
independent of $\eps$. The same estimates and the uniform
lower bound for the resulting coefficient matrix follow from
the spanning condition and compactness.

The following theorem provides the $C^1$-expansion
of the reduced energy functional.
Its proof is deferred to
Appendix~\ref{app:reduction-details-high}.
\begin{theorem}\label{thm:common-full-C1}
As $\eps\downarrow0$, we have
\begin{equation}\label{eq:reduced-energy}
  \widetilde J_\eps(A)=E(Q)+\eps^{\frac{N-2}{N-4}}
 \left[I(A)+o(1)\right],
\end{equation}
and, for every coordinate
$\alpha=d,\xi_i,a_i,c_{kl}$,
\[
 \partial_\alpha\widetilde J_\eps(A)
 =\eps^{\frac{N-2}{N-4}}
       \bigl[\partial_\alpha I(A)+o(1)\bigr]
\]
where
\begin{equation}\label{eq:general-leading}
 I(A)=\beta_N\tau(\xi)\gamma_1(a,c)d^{N-2}
               -\tfrac12 \gamma_2(a,c)d^2,\quad A=(d,\xi,a,c).
\end{equation}
Here $E(Q)$ is defined in \eqref{Energia}, $\tau(\xi)=H(\xi,\xi)$ is the Robin function,  $\gamma_1$ and $\gamma_2$ are as in \eqref{eq:universal-c-B} and $\beta_N$ is a positive constant.  
The terms $o(1)$ tend to zero uniformly for
$A=(d,\xi,a,c)$ in compact subsets of the parameter space.
\end{theorem}

\section{Proof of the general existence theorem}\label{sec:general-existence}
 
We seek a compact region on which every sufficiently small $C^1$ perturbation of
the leading term $I$ in \eqref{eq:general-leading} has an interior
critical point. Since $\gamma_2(a,c)>0$
and the Robin function $\tau$ is positive in $\Omega$, the equation
\[
 \partial_dI
 =d\big[(N-2)\beta_N\tau(\xi)\gamma_1(a,c)d^{N-4}-\gamma_2(a,c)\big]=0
\]
has a positive solution precisely when $(a,c)$ belongs to
\[
 C_+:=\{(a,c):\gamma_1(a,c)>0\}=\{(a,c):(\mathcal KQ)(-\Theta_c a)\not=0\}.
\]
For these parameters the solution is unique and is given by
\begin{equation}
 d_*=d_*(\xi,a,c):=
 \left[\frac{\gamma_2(a,c)}
 {(N-2)\beta_N\tau(\xi)\gamma_1(a,c)}\right]^{1/(N-4)}.
\end{equation}
At this scale $\partial_{dd}I(d_*,\xi,a,c)=(N-4)\gamma_2(a,c)>0$.
Evaluating $I$ at $d_*$ gives
\begin{equation}\label{eq:universal-normalized-product}
 I(d_*(\xi,a,c),\xi,a,c)
 =-\frac{N-4}{2(N-2)}\,\gamma_2(a,c)d_*^2
 =-C_N\,\frac{\Gamma_Q(a,c)}{\tau(\xi)^{2/(N-4)}},
\end{equation}
where $C_N=\frac{N-4}{2(N-2)}[(N-2)\beta_N]^{-2/(N-4)}$ and
$\Gamma_Q$ is the $C^2$ function on $C_+$ defined in
\eqref{eq:Gamma-intro}.

Since $\partial_dI=0$ at $d=d_*$, the critical point equations for $I$ are
\[
 d=d_*(\xi,a,c),\qquad \nabla\tau(\xi)=0,\qquad D_{(a,c)}\Gamma_Q(a,c)=0 .
\]
Both $\gamma_1$ and $\gamma_2$ depend on $(a,c)$ only through {$v=-\Theta_c a$}.
Hence $\Gamma_Q$ is constant on each fibre of the map $(a,c)\mapsto {-\Theta_c a}$.
On a positive-dimensional fibre, variations tangent to the fibre leave
$\Gamma_Q$ unchanged, so even a strict minimum in the variable {$v=-\Theta_c a$}
need not give a strict minimum at an individual pair $(a,c)$.
We therefore seek a compact block in which every sufficiently small
$C^1$ perturbation of $I$ has a critical point. The location of this
point within the block may depend on the perturbation.

There exists a compact domain $U\Subset\Omega$ with smooth boundary such that
\[
 \partial_{\nu_U}\tau=|\nabla\tau|>0\qquad\text{on }\partial U.
\]
Indeed, $\tau$ tends to $+\infty$ at $\partial\Omega$ and attains its
minimum in $\Omega$. Choose a regular value $L>\min_\Omega\tau$ and take
$U$ to be the closure of a component of $\{\tau<L\}$ containing a minimum.

{  For every nonempty compact $\mathcal V\Subset C_+$, choose}
$0<\kappa<{  \min_{U\times\mathcal V}d_*}$. The formula for $\partial_dI$ gives,
for $\xi\in U$ and {  $(a,c)\in\mathcal V$,}
\begin{equation}\label{eq:scale-face-signs}
 \partial_dI(d_*-\kappa,\xi,a,c)<0<
 \partial_dI(d_*+\kappa,\xi,a,c).
\end{equation}

\begin{proposition}\label{prop:product-Conley}
Let $\mathcal V\Subset C_+$ be a nonempty compact domain with
smooth, possibly empty, boundary in a smooth internal parameter manifold
of any dimension. Assume that
\begin{equation}\label{eq:common-product-signs}
 \partial_{\nu_{\mathcal V}}\Gamma_Q>0
 \quad\text{on }\partial\mathcal V,
\end{equation}
where $\nu_{\mathcal V}$ is the outward unit normal with respect to a
Riemannian metric $g_{\mathcal V}$ on the $(a,c)$-parameter space. Then for every
sufficiently small $\kappa>0$, every sufficiently small $C^1$ perturbation
of $I$ has an interior critical point in the block
\[
 M=\{(d,\xi,a,c):\xi\in U,\ (a,c)\in\mathcal V,\ |d-d_*(\xi,a,c)|\le\kappa\}.
\]
{  In particular, the restriction of $\widetilde J_\eps$ to the chosen parameter manifold has a critical point in the interior of $M$ for all sufficiently small $\eps>0$, provided the reduction is defined on a neighborhood of $M$.}
\end{proposition}

\begin{proof}
A point of $M$ lies on its boundary if at least one of the following
holds: $\xi\in\partial U$, $(a,c)\in\partial\mathcal V$, or
$|d-d_*(\xi,a,c)|=\kappa$. Thus the boundary consists of four faces,
each regarded as a subset of $M$:
\[
\begin{aligned}
F_{\mathrm{inf}}
  &=\{(d,\xi,a,c)\in M : d=d_*(\xi,a,c)-\kappa\},\\
F_{\mathrm{sup}}
  &=\{(d,\xi,a,c)\in M : d=d_*(\xi,a,c)+\kappa\},\\
F_U
  &=\{(d,\xi,a,c)\in M : \xi\in\partial U\},\\
F_{\mathcal V}
  &=\{(d,\xi,a,c)\in M : (a,c)\in\partial\mathcal V\}.
\end{aligned}
\]
Hence
\[
\partial M
=F_{\mathrm{inf}}\cup F_{\mathrm{sup}}\cup F_U\cup F_{\mathcal V}.
\]
These faces may intersect. For example, if $\xi\in\partial U$ and
$d=d_*(\xi,a,c)+\kappa$, then the point belongs to both $F_U$
and $F_{\mathrm{sup}}$.

{To determine the signs on the faces, use the coordinate
$s=d-d_*(\xi,a,c)$. The map
\[
 (s,\xi,a,c)\longmapsto (d_*(\xi,a,c)+s,\xi,a,c)
\]
identifies $[-\kappa,\kappa]\times U\times\mathcal V$ with $M$.
We use the product metric in these coordinates. In the original
coordinates this amounts to equipping a neighborhood of $M$ with
\[
 \bigl(\mathrm d(d-d_*)\bigr)^2+g_U+g_{\mathcal V},
\]
where $g_U$ is the Euclidean metric and $g_{\mathcal V}$ is the
metric in \eqref{eq:common-product-signs}. Thus, when differentiating
in a direction normal to a lateral face, we keep $s$ fixed.}
In this metric, $\partial_d$ has
unit length and is orthogonal to the level sets of $d-d_*$.
The outward unit normals on $F_{\mathrm{inf}}$ and $F_{\mathrm{sup}}$
are therefore $-\partial_d$ and $\partial_d$, respectively.
By \eqref{eq:scale-face-signs}, the outward derivative of $I$ is positive
on both scale faces.

On the lateral faces the outward unit normals are
\[
\begin{aligned}
 \nu_{F_U}&=\nu_U+(\partial_{\nu_U}d_*)\,\partial_d,\\
 \nu_{F_{\mathcal V}}&=\nu_{\mathcal V}
                 +(\partial_{\nu_{\mathcal V}}d_*)\,\partial_d .
\end{aligned}
\]
Indeed, each of these vectors keeps $d-d_*$ fixed and projects to
the outward unit normal of the corresponding base face. Here
\[
 \partial_{\nu_U}d_*=\nabla_\xi d_*\cdot\nu_U(\xi),
 \qquad
 \partial_{\nu_{\mathcal V}}d_*
 =D_{(a,c)}d_*[\nu_{\mathcal V}(a,c)] .
\]
On the graph $d=d_*(\xi,a,c)$ we have $\partial_dI=0$.
Hence the chain rule and \eqref{eq:universal-normalized-product} give
\[
\begin{aligned}
 \left.\partial_{\nu_{F_U}}I\right|_{d=d_*}
 &={\partial_{\nu_U}\big[I(d_*,\cdot)\big]}
 =\frac{2C_N\Gamma_Q(a,c)}{(N-4)\tau(\xi)^{(N-2)/(N-4)}}
       \,\partial_{\nu_U}\tau>0,\\
 \left.\partial_{\nu_{F_{\mathcal V}}}I\right|_{d=d_*}
 &={\partial_{\nu_{\mathcal V}}\big[I(d_*,\cdot)\big]}
 =-\frac{C_N}{\tau(\xi)^{2/(N-4)}}
       \,\partial_{\nu_{\mathcal V}}\Gamma_Q<0 .
\end{aligned}
\]
By continuity and compactness, both signs persist on the respective
lateral faces for all sufficiently small $\kappa>0$. Fix such a
$\kappa$. Since each face is compact, every $g$ sufficiently close
to $I$ in $C^1(M)$ satisfies the same strict inequalities,
with the outward normal taken separately on each face. Thus
\begin{equation}\label{eq:entry-face-signs}
\partial_\nu g>0\quad\text{on } F_{\mathrm{inf}},\ F_{\mathrm{sup}}\text{ and } F_U
\end{equation}
and
\begin{equation}\label{eq:exit-face-signs}
\partial_\nu g<0\quad\text{on } F_{\mathcal V}.
\end{equation}

Assume first that $g\in C^{1,1}_{\mathrm{loc}}$ on a neighborhood
of $M$. Then $-\nabla g$ is locally Lipschitz, so its trajectories
are unique and depend continuously on their initial points.

Suppose, for a contradiction, that $g$ has no critical point in $M$.
Since $M$ is compact and $|\nabla g|$ is continuous, we have
\[
\min_M |\nabla g|>0.
\]

Let $A(t)$ be a trajectory of the negative gradient flow with
$A(0)\in M$. For as long as the trajectory remains in $M$,
\[
\frac{\mathrm d}{\mathrm dt}g(A(t))
=-|\nabla g(A(t))|^2\le -\bigl(\min_M|\nabla g|\bigr)^2.
\]
Integrating from $0$ to $t$ gives
\[
g(A(t))\le g(A(0))-\bigl(\min_M|\nabla g|\bigr)^2t.
\]
Since $g(A(t))\ge \min_M g$ whenever $A(t)\in M$, it follows that
\[
t\le \frac{g(A(0))-\min_M g}{\bigl(\min_M|\nabla g|\bigr)^2}.
\]
{This bound is uniform in the initial point. A trajectory
that stays in $M$ can be continued by compactness, so it must leave
$M$ in finite forward time.

Write $\Phi_t(A_0)$ for the flow and, for $A_0\in M$, set
\[
 T(A_0)=\inf\{t\ge0:\Phi_t(A_0)\notin M\}.
\]
For $A_0\in\operatorname{int}M$, the first contact with the boundary
cannot occur on an entrance face, even at a corner. Indeed, let $h$ be
a local defining function for such a face, with $h<0$ on the interior
side and $\nabla h\ne0$ on the face. At a first contact from the
interior, the left derivative of $h(\Phi_t(A_0))$ must be nonnegative,
whereas \eqref{eq:entry-face-signs} gives
\[
 \frac{\mathrm d}{\mathrm dt}h(\Phi_t(A_0))
 =-|\nabla h|\,\partial_\nu g<0
\]
at contact. Thus the first contact occurs on $F_{\mathcal V}$,
where \eqref{eq:exit-face-signs} forces an immediate crossing out of
$M$. The contact time is therefore $T(A_0)$. If
$\partial\mathcal V=\varnothing$, there is no exit face and we already
have a contradiction.}

{Suppose now that $\partial\mathcal V\ne\varnothing$.
Fix $\xi_0\in\operatorname{int}U$ and, for $z\in\mathcal V$, set
\[
 A_0(z)=(d_*(\xi_0,z),\xi_0,z),\qquad T_z=T(A_0(z)).
\]
Here $z$ denotes the internal parameter independently of the choice of
a rotation chart. If $z\in\partial\mathcal V$, the trajectory starts on
$F_{\mathcal V}$ and points strictly outwards, so $T_z=0$.

We claim that $z\mapsto T_z$ is continuous. For $0<t<T_z$, the
trajectory segment up to time $t$ is a compact subset of
$\operatorname{int}M$. Continuous dependence on initial data gives
$T_{z'}>t$ for all $z'$ close to $z$. Conversely, by transversality
there are times $t>T_z$ arbitrarily close to $T_z$ for which
$\Phi_t(A_0(z))\notin M$. Since $M$ is closed, nearby trajectories
also lie outside $M$ at time $t$, and hence $T_{z'}\le t$.
This upper bound also proves continuity when $T_z=0$.

Let $\pi_{\mathcal V}$ denote projection onto the internal parameter.
The map
\[
 R:\mathcal V\longrightarrow\partial\mathcal V,\qquad
 R(z)=\pi_{\mathcal V}\bigl(\Phi_{T_z}(A_0(z))\bigr)
\]
is continuous and satisfies $R(z)=z$ on $\partial\mathcal V$.}

Thus $R$ would be a retraction of $\mathcal V$ onto $\partial\mathcal V$,
contradicting Lemma~\ref{lem:no-boundary-retraction} below.
Hence $g$ has a critical point in $M$. The strict face inequalities
place it in the interior.

Finally, let $g\in C^1$ and suppose that $g$ has no critical point
in $M$. By compactness, $\min_M|\nabla g|>0$. {Choose smooth functions $g_j$ on a neighborhood
of $M$ converging to $g$ in $C^1(M)$, using local mollification and
a partition of unity. For large $j$,
\[
 \min_M|\nabla g_j|\ge\tfrac12\min_M|\nabla g|>0,
\]
and the strict signs on the finitely many compact faces persist.
This contradicts the preceding argument applied to $g_j$.}

In our application, for fixed $\varepsilon>0$ we take
\[
 g_\varepsilon(d,\xi,a,c)
 =\frac{ \widetilde J_\varepsilon(d,\xi,a,c)-E(Q)}
        {\varepsilon^{(N-2)/(N-4)}}.
\]
{Theorem~\ref{thm:common-full-C1}, applied in finitely many charts covering $M$, gives}
\[
 \frac{ \widetilde J_\varepsilon-E(Q)}
      {\varepsilon^{(N-2)/(N-4)}}\longrightarrow I
 \qquad\text{in } C^1(M).
\]
Thus for sufficiently small $\varepsilon$ the proposition applies
to this $g_\varepsilon$. Its critical point in the variables $(d,\xi,a,c)$ is
also a critical point of $ \widetilde J_\varepsilon$, since $E(Q)$
and the positive factor $\varepsilon^{(N-2)/(N-4)}$ are independent
of all four parameters.
\end{proof}

\begin{lemma}\label{lem:no-boundary-retraction}
Let $V$ be a compact manifold with nonempty boundary.
There is no continuous map $R:V\to\partial V$ such that $R(x)=x$
for every $x\in\partial V$.
\end{lemma}

\begin{proof}
We use homology with coefficients in $\mathbb Z_2$.
Let $i:\partial V\hookrightarrow V$ be the inclusion. If such a map
$R$ existed, then $R\circ i=\mathrm{id}_{\partial V}$, so
$R_*\circ i_*=\mathrm{id}$ on $H_{\dim V-1}(\partial V;\mathbb Z_2)$.
In particular, $i_*$ would be injective.

The boundary homomorphism in the exact sequence of the pair
$(V,\partial V)$ sends the relative fundamental class $[V,\partial V]$
to the fundamental class $[\partial V]$. This class is nonzero,
since its component on each connected component of $\partial V$
is the mod-two fundamental class of that component.
By exactness, $i_*[\partial V]=0$, contradicting injectivity.
\end{proof}

We now construct, for every sign-changing profile $Q$, a compact domain
$\mathcal V\Subset C_+$ satisfying the boundary condition of
Proposition~\ref{prop:product-Conley}. We use the variable $v=-\Theta_c a$
and the coefficients $\widehat\gamma_i(v)=\gamma_i(a,c)$ introduced
in Remark~\ref{rem:gammahat}. Accordingly, we write
$\widehat\Gamma_Q(v)=\Gamma_Q(a,c)$ whenever $\widehat\gamma_1(v)>0$.

{The integral representation of $\widehat\gamma_2$ below
will allow us to control $\widehat\Gamma_Q$ both near the nodal set
of $\mathcal KQ$ and at infinity. In particular, even when
$(\mathcal KQ)(v)$ vanishes, $\widehat\gamma_2(v)$ remains positive.}

\begin{lemma} \label{lem:Kelvin-H}{The two coefficients satisfy}
\begin{equation}\label{eq:Kelvin-Gamma-identity}
 \widehat\gamma_1(v)=[(\mathcal KQ)(v)]^2,\qquad
 \widehat\gamma_2(v)=\int_{\R^N}\frac{\widehat\gamma_1(z)}{|z-v|^4}\,\dd z>0
 \qquad(v\in\R^N).
\end{equation}
Both coefficients are $C^2$ on $\R^N$ and smooth on
$\{\widehat\gamma_1>0\}$. On this open set,
\[
 \widehat\Gamma_Q(v)=
 \frac{\widehat\gamma_2(v)^{(N-2)/(N-4)}}
      {\widehat\gamma_1(v)^{2/(N-4)}}
\]
is smooth as well.
\end{lemma}
\begin{proof}
The first identity follows from \eqref{eq:universal-c-B}. To obtain
the second, take $a=-v$ and $\Theta_c=I$. The Kelvin representation gives
$W_{-v,0}(y)=|y|^{2-N}(\mathcal KQ)(y/|y|^2+v)$.
Changing variables $z=y/|y|^2+v$ in $\int_{\R^N}W_{-v,0}^2\,\dd y$
{gives the second identity, since
$|y|=|z-v|^{-1}$ and $|y|^{4-2N}\,\dd y=|z-v|^{-4}\,\dd z$.} It is finite since
$\widehat\gamma_1\in L^1(\R^N)\cap L^\infty(\R^N)$ by
Lemma~\ref{lem:fixed-Q-monopole} and $N>4$. It is positive since
$Q$ is nonzero. Global $C^2$ regularity follows from
$\widehat\gamma_i(v)=\gamma_i(-v,0)$ and
Lemma~\ref{lem:universal-compact-bounds}.

Fix $v_0$ with $\widehat\gamma_1(v_0)>0$, and choose $r>0$ with
$\overline{B_{4r}(v_0)}\subset\{\widehat\gamma_1>0\}$.
On this ball elliptic bootstrapping gives $\mathcal KQ\in C^\infty$,
since the nonlinearity is smooth away from zero. Take
$\chi\in C_c^\infty(B_{2r}(0))$ equal to one on $B_r(0)$. For $v\in B_r(v_0)$,
\[
 \widehat\gamma_2(v)=
 \int_{\R^N}\frac{\chi(w)}{|w|^4}\widehat\gamma_1(v+w)\,\dd w
 +\int_{\R^N}\frac{1-\chi(z-v)}{|z-v|^4}\widehat\gamma_1(z)\,\dd z .
\]
For every multi-index $\alpha$, the corresponding
$v$-derivative of the first integrand satisfies
\[
\left|
\partial_v^\alpha
\left(\frac{\chi(w)}{|w|^4}
\widehat\gamma_1(v+w)\right)
\right|
\le C_\alpha\mathbf{1}_{B_{2r}(0)}(w)|w|^{-4},
\]
uniformly for $v\in B_r(v_0)$.
The right-hand side is integrable since $N>4$.
For the second integral, the regularized kernel
has bounded derivatives of all orders, while
$\widehat\gamma_1\in L^1(\R^N)$.
Differentiation under the integral sign thus yields
$\widehat\gamma_2\in C^\infty(B_r(v_0))$.
The smoothness of $\widehat\Gamma_Q$ follows immediately.
\end{proof}

\begin{proposition} 
\label{prop:automatic-Kelvin-block}
{If $Q$ changes sign, there exists} a nodal domain $D$ of $\mathcal KQ$ on
which $\widehat\Gamma_Q$ has compact sublevels. More precisely, every
bounded nodal domain has this property, and if $Q(0)=0$ every nodal
domain has it. Thus there exists a nonempty smooth compact domain
$D_0\Subset D$ with $\partial_\nu\widehat\Gamma_Q>0$ on $\partial D_0$.
On the full internal manifold, the set
\begin{equation}\label{eq:automatic-full-block}
 \mathcal V=\{(a,\Theta_c)\in\R^N\times\SO(N):-\Theta_c a\in D_0\}
\end{equation}
is a nonempty compact domain with smooth boundary, contained in $C_+$,
and satisfies $\partial_\nu\Gamma_Q>0$ on its boundary.
\end{proposition}
\begin{proof}
First, if $v_j\to v$ with $(\mathcal KQ)(v)=0$ and $(\mathcal KQ)(v_j)\ne0$, Lemma~\ref{lem:Kelvin-H}
gives $\widehat\gamma_2(v_j)\to \widehat\gamma_2(v)>0$, so $\widehat\Gamma_Q(v_j)\to+\infty$.
For a nodal domain $D$ (a connected component of $\{(\mathcal KQ)>0\}$ or
$\{(\mathcal KQ)<0\}$), continuity implies $(\mathcal KQ)=0$ on its finite boundary. Thus each
sublevel is compactly contained in $D$ whenever $D$ is bounded.

{If $Q(0)\ne0$, we can choose a bounded nodal domain. Indeed,}
\[
 (\mathcal KQ)(v)=|v|^{2-N}\left[Q(0)+O(|v|^{-1})\right]
 \qquad (|v|\to\infty).
\]
Hence $(\mathcal KQ)$ has the sign of $Q(0)$ outside a large ball. As Kelvin
transformation preserves both signs, a nodal domain of the opposite
sign exists, and it is bounded.

{If $Q(0)=0$, we show that $\widehat\Gamma_Q$ tends to
infinity even along an unbounded nodal domain. In this case, local} $C^1$ regularity gives
$|(\mathcal KQ)(v)|\le C|v|^{1-N}$ for $|v|\ge1$. Choose $R\ge1$ with
$m_0=\int_{B_R}\widehat\gamma_1(z)\,\dd z>0$. For $|v|\ge2R$,
\[
 \widehat\gamma_2(v)\ge (3|v|/2)^{-4}m_0.
\]
It follows that, for $(\mathcal KQ)(v)\ne0$ and $|v|\ge2R$,
\begin{equation}\label{eq:Kelvin-infinity-coercivity}
 \widehat\Gamma_Q(v)\ge c\,
 |v|^{-4(N-2)/(N-4)+4(N-1)/(N-4)}
 =c|v|^{4/(N-4)}\longrightarrow+\infty.
\end{equation}
Thus a sequence in any finite sublevel cannot escape to infinity,
nor can it approach a finite boundary point of $D$. This proves
compactness of every sublevel in this case as well.

Since $\widehat\Gamma_Q$ has compact sublevels in $D$, it attains its
minimum at some $v_0\in D$. By Lemma~\ref{lem:Kelvin-H}, $\widehat\Gamma_Q$
is smooth on $D$, so Sard's theorem yields a regular value
$t>\widehat\Gamma_Q(v_0)$. No nondegeneracy of the minimum is required.
Let $D_0$ be the closure of the component of
$\{v\in D:\widehat\Gamma_Q(v)<t\}$ containing $v_0$. Compactness of the
sublevel and the regular-level theorem show that $D_0$ is a compact
smooth domain, $D_0\Subset D$, with boundary contained in
$\{\widehat\Gamma_Q=t\}$. In detail, at every boundary point the implicit
function theorem identifies the local sublevel with a half ball; its
connected interior must belong to the chosen component. Hence the
closure has no additional boundary singularities. The outward unit
normal satisfies $\partial_\nu\widehat\Gamma_Q=|\nabla\widehat\Gamma_Q|>0$.
In particular $|(\mathcal KQ)|$ has a strictly positive minimum on $D_0$.

The change of variables $(a,\Theta)\mapsto(-\Theta a,\Theta)$ is a global smooth diffeomorphism of
$\R^N\times\SO(N)$ with inverse $(v,\Theta)\mapsto(-\Theta^{-1}v,\Theta)$.
Thus $\mathcal V$ is diffeomorphic to $D_0\times\SO(N)$ and is compact with smooth
boundary, and it is contained in $C_+$. For the pullback of a product
metric, the identity $\Gamma_Q(a,c)=\widehat\Gamma_Q(-\Theta_c a)$ gives
$\partial_\nu\Gamma_Q=|\nabla\widehat\Gamma_Q|>0$ on $\partial\mathcal V$.
In fact the inequality holds for any smooth Riemannian metric, since
$\Gamma_Q=t$ is a regular defining level with the interior on the
sublevel side. This concludes the proof.
\end{proof}

 \begin{proof}[Proof of Theorem~\ref{thm:intro-general}]
{By the classification of positive finite-energy solutions of
\eqref{eq:Yamabe-intro} due to Caffarelli, Gidas and Spruck
\cite{CaffarelliGidasSpruck1989}, the case in which $Q$ has constant
sign reduces to the classical single-bubble construction for the
Brezis--Nirenberg problem. See Rey~\cite{Rey1990} for the construction
at a nondegenerate critical point of the Robin function.
We therefore restrict ourselves to the case in which $Q$ changes sign.}

Take $\mathcal V$ from Proposition~\ref{prop:automatic-Kelvin-block} and fix $U$ and $\kappa$ as in Proposition~\ref{prop:product-Conley}. The block $M$ is compact in the full parameter manifold. A finite cover by rotation charts and Theorem~\ref{thm:common-full-C1} give convergence of $(\widetilde J_\eps-E(Q))/\eps^{(N-2)/(N-4)}$ to $I$ in $C^1(M)$. Proposition~\ref{prop:product-Conley} gives a critical point $A_\eps$ in the interior of $M$. By Proposition~\ref{prop:critical-iff-czero}, $u_\eps=PQ_{A_\eps}+\phi_{A_\eps}$ solves \eqref{eq:BN-intro}. Proposition~\ref{prop:nonlinear-solve} gives $\|\phi_{A_\eps}\|\to0$.

{We verify the convergence in Definition~\ref{blowup}.
Write $A_\eps=(d_\eps,\xi_\eps,a_\eps,c_\eps)$ in local coordinates.
By compactness of $M$,
\[
 \delta_\eps=d_\eps\eps^{1/(N-4)}\asymp\eps^{1/(N-4)},
\]
and the centres and internal parameters remain in fixed compact subsets
of $\Omega$ and $\R^N\times\SO(N)$, respectively. Extend $PQ_{A_\eps}$,
$\phi_{A_\eps}$ and $u_\eps$ by zero outside $\Omega$. Using the cutoff
$\chi_{\xi_\eps}$ from the proof of Proposition~\ref{prop:linear-inverse}
and the decay estimates in Lemma~\ref{lem:universal-compact-bounds}, we obtain
\[
 \|PQ_{A_\eps}-Q_{A_\eps}\|_{D^{1,2}(\R^N)}
 \le \|(1-\chi_{\xi_\eps})Q_{A_\eps}\|_{D^{1,2}(\R^N)}
 \le C\delta_\eps^{(N-2)/2}.
\]
Since translation and critical rescaling preserve the Dirichlet norm,
\[
\begin{aligned}
 &\big\|\delta_\eps^{(N-2)/2}u_\eps(\xi_\eps+\delta_\eps\,\cdot)
       -W_{a_\eps,c_\eps}\big\|_{D^{1,2}(\R^N)}\\
 &\qquad=\|u_\eps-Q_{A_\eps}\|_{D^{1,2}(\R^N)}
 \le C\delta_\eps^{(N-2)/2}+\|\phi_{A_\eps}\|\longrightarrow0.
\end{aligned}
\]
The Sobolev inequality gives convergence in $L^{2^*}(\R^N)$ as well.
Since the conformal action preserves the $L^{2^*}$ norms of the positive
and negative parts separately, we have
$\|u_\eps^\pm\|_{L^{2^*}(\Omega)}\to\|Q^\pm\|_{L^{2^*}(\R^N)}>0$.}
\end{proof}

\section{Applications to known nodal Yamabe profiles}\label{sec:applications}

{We apply Theorem~\ref{thm:intro-general} to four families
of nodal solutions. In each application we first fix the entire profile
and then let $\eps\to0$. The threshold for $\eps$ may depend on the
chosen profile.}

Some of the cited constructions use the normalization
\begin{equation}\label{eq:application-normalization}
 -\Delta q=\kappa_N|q|^{p-1}q,\qquad
 \kappa_N=\frac{N(N-2)}4,\qquad p=\frac{N+2}{N-2}.
\end{equation}
{Set $Q=\kappa_N^{1/(p-1)}q$. Then $Q$ solves
\eqref{eq:Yamabe-intro} and $p|Q|^{p-1}=p\kappa_N|q|^{p-1}$, so the
two linearized operators coincide. Each generator in \eqref{zeta}
is linear in the profile and is therefore multiplied by the same
factor $\kappa_N^{1/(p-1)}$. Thus the normalization preserves geometric
nondegeneracy.

We also record why a classification of bounded solutions of the
linearized equation suffices for our purposes. If $Z\in D^{1,2}(\R^N)$
satisfies $-\Delta Z=VZ$ with $V=p|Q|^{p-1}$, then
$V\in L^\infty(\R^N)$ by Lemma~\ref{lem:fixed-Q-monopole}.
The local boundedness estimate for this equation and H\"older's inequality give
\[
 \|Z\|_{L^\infty(B_1(x))}
 \le C\|Z\|_{L^2(B_2(x))}
 \le C'\|Z\|_{L^{2^*}(\R^N)},
\]
with constants independent of $x$. Hence $Z$ is bounded on $\R^N$.
Conversely, all the conformal generators in \eqref{zeta} belong to
$D^{1,2}(\R^N)$ by the estimates in Section~\ref{sec:approximation}.}

\subsection{The symmetric one-node Fern\'andez--Petean solution}\label{sec:petean-block}

Let $N=2k-1$, with $k$ sufficiently large for the full nondegeneracy
result of {Neves and Pistoia~\cite{NevesPistoia2026}}, and write
$x=(x',x'')\in\R^k\times\R^{k-1}$. The normalized Euclidean profile is
\[
 Q(x)=C\left(\frac{2}{1+|x|^2}\right)^{(N-2)/2}
 w\left(\arccos\left(\frac{8|x'|^2}{(1+|x|^2)^2}-1\right)\right),
\]
where {$C=\kappa_N^{1/(p-1)}$ for the normalization of $w$ in \cite{NevesPistoia2026}}, and
$w$ is the symmetric one-node solution with its unique zero at
$\pi/2$; see \cite{FernandezPetean2020,NevesPistoia2026}. Its spherical
nodal set is $S^{k-1}(1/\sqrt2)\times S^{k-1}(1/\sqrt2)$.
The displayed formula gives invariance under $O(k)\times O(k-1)$ and
under Kelvin inversion. Its two nodal domains are inherited from the
spherical solution, since removing the stereographic pole does not
disconnect either open nodal domain in dimension $N\ge5$.

{Neves and Pistoia~\cite[Theorem~A]{NevesPistoia2026}
identify the full kernel in $D^{1,2}(\R^N)$ at the stereographic
image of the spherical solution. For all sufficiently large $k$,
this kernel has dimension $k(k+2)$ and is spanned by infinitesimal
conformal transformations. The identification with the spherical
kernel is given by the same weighted stereographic projection as for
the solution itself. More precisely, if $\pi$ denotes stereographic
projection from the last coordinate pole, the map
\[
 \psi\longmapsto
 \left(\frac{2}{1+|x|^2}\right)^{(N-2)/2}\psi(\pi^{-1}(x))
\]
takes the kernel in $H^1(S^N)$ isomorphically onto the kernel in
$D^{1,2}(\R^N)$ by conformal covariance. The restriction to sufficiently
large $k$ is needed here because the nondegeneracy result valid for
every $k\ge2$ in \cite[Theorem~B]{NevesPistoia2026} concerns only the
$O(k)\times O(k)$-invariant subspace on the sphere.}

\begin{proof}[Proof of Corollary~\ref{thm:intro-petean}]
The normalized profile $Q$ is a finite-energy nodal solution of
\eqref{eq:Yamabe-intro} and satisfies geometric nondegeneracy by the
preceding argument. Apply Theorem~\ref{thm:intro-general}.
\end{proof}

\subsection{Crown solutions}\label{subsec:crown-block}

The solutions constructed in \cite[Theorem~1]{DMPPP}, in the
normalization of \eqref{eq:Yamabe-intro}, have the form
\begin{equation}\label{eq:crown-common}
 Q_k=U-\sum_{j=1}^k U_{j,k}+\Phi_k,\qquad
 U_{j,k}(x)=\mu_k^{-(N-2)/2}U((x-\xi_{j,k})/\mu_k),
\end{equation}
where $U(x)=[N(N-2)]^{(N-2)/4}(1+|x|^2)^{-(N-2)/2}$ and
$\mu_k\sim c_N k^{-2}$ for a dimensional constant $c_N>0$.
The centres form a regular $k$-gon in $\R^2\times\{0\}$, of radius
$\sqrt{1-\mu_k^2}$ in the Kelvin-invariant construction. These profiles
are invariant under the planar rotation by $2\pi/k$, reflections in
the transverse coordinates and Kelvin inversion. 

{Under condition (1.29) of their paper, Musso and
Wei~\cite[Theorem~1.1]{MWnondeg} prove that every bounded solution
of the linearized equation is a linear combination of conformal
generators. In the discussion following the theorem, they explain
how to avoid resonance by passing to a subsequence even if this
condition fails. This suffices for our purposes. Indeed, by the
boundedness estimate at the beginning of this section, for each
$N\ge5$ there is an unbounded set $\mathscr K_N$ of indices $k$
for which $Q_k$ is geometrically nondegenerate in $D^{1,2}(\R^N)$.}

\begin{proof}[Proof of Corollary~\ref{thm:intro-profile}]
Fix a sufficiently large $k\in\mathscr K_N$. The entire solution $Q_k$
is nodal, has finite energy, and is geometrically nondegenerate by the
preceding results. Theorem~\ref{thm:intro-general} therefore gives the
claimed family of solutions for all sufficiently small $\eps>0$.
\end{proof}

\subsection{Orthogonal-crown solutions}\label{subsec:mmw-application}

Medina, Musso and Wei \cite{MedinaMussoWei2019} construct nodal
solutions by surrounding a central positive bubble by two families
of negative bubbles in orthogonal coordinate planes. {For every $N\ge4$, they obtain a sequence of
geometrically nondegenerate solutions of
\eqref{eq:application-normalization} with arbitrarily large energy.
We use nondegeneracy only along this sequence.} In the corresponding construction theorem,
the approximation before normalization has the form
\[
 q_{k,h}=U_0-\sum_{i=1}^{k}U^0_{\mu,\xi_i}
                 -\sum_{l=1}^{h}U^0_{\lambda,\eta_l}+\phi_{k,h},
\]
where $U_0(x)=(2/(1+|x|^2))^{(N-2)/2}$,
$U^0_{s,z}(x)=s^{-(N-2)/2}U_0((x-z)/s)$, and the centres $\xi_i$ and
$\eta_l$ are located on regular polygons in the first two and the
next two coordinate directions, respectively. 

\begin{proof}[Proof of Corollary~\ref{thm:intro-mmw}]
For $N\ge5$, normalize the nondegenerate sequence as in
\eqref{eq:application-normalization}. Each resulting profile $R_j$
is a geometrically nondegenerate, finite-energy nodal solution of
\eqref{eq:Yamabe-intro}. For each fixed $j$ the conclusion follows
from Theorem~\ref{thm:intro-general}.
\end{proof}

\subsection{Double-crown solutions}\label{subsec:double-crown}

Let $q_k^{(t)}$, $t\in\{0,1\}$, denote the double-crown solutions of
\eqref{eq:application-normalization} from
\cite{MedinaMusso2021,LiSun2026,LiuSun2026}. In the conformal
representation used in \cite[(1.3)--(1.4)]{LiuSun2026}, they have the
form
\[
 q_k^{(t)}=U_0-\sum_{j=1}^k\sum_{\sigma\in\{+,-\}}
 U^0_{\mu,\zeta_{j,\sigma}}+\varphi_k^{(t)},
\]
where $U_0$ and $U^0_{\mu,\zeta}$ are as in the preceding subsection,
and, suppressing the dependence of $r$, $h$ and $\mu$ on $k$ and $t$,
\[
 \begin{aligned}
 \zeta_{j,\pm}&=(r\cos\theta_{j,\pm},r\sin\theta_{j,\pm},
                 \pm h,0,\ldots,0),\\
 \theta_{j,+}&=\frac{2\pi(j-1)}{k},\qquad
 \theta_{j,-}=\frac{2\pi(j-1+t/2)}{k},\\
 r^2+h^2+\mu^2&=1,\qquad
 \mu\asymp k^{-2},\qquad h\asymp k^{-(N-3)/(N-1)}.
 \end{aligned}
\]
The two configurations are aligned for $t=0$ and staggered for $t=1$.
{For both configurations, Liu and Sun~\cite[Theorem~1.2]{LiuSun2026}
prove that for every $N\ge4$ and all sufficiently large $k$, the
kernel in $D^{1,2}(\R^N)$ has dimension $4N-2$ and is spanned by
conformal generators. Their statement uses the complex span of real
generators. Taking real parts gives the corresponding assertion over
$\R$. Thus both families are geometrically nondegenerate after the
normalization}
\[
 Q_k^{(t)}=\kappa_N^{1/(p-1)}q_k^{(t)}.
\]

\begin{proof}[Proof of Corollary~\ref{cor:intro-double-crown}]
For $N\ge5$, each normalized profile $Q_k^{(t)}$ is a geometrically
nondegenerate nodal finite-energy solution of \eqref{eq:Yamabe-intro}.
Fixing $k$ and $t$, we apply Theorem~\ref{thm:intro-general}.
\end{proof}

\appendix
\section{Expansion of the projected energy}\label{app:projected-energy-C1}

{  We first expand $J_\eps(PQ_A)$ and then estimate its parameter derivatives. Throughout both appendices, $F(s)=|s|^{p+1}/(p+1)$ denotes the primitive of $f$ satisfying $F(0)=0$.}
{We regard $\delta$ as an independent variable and keep
$\eps$ fixed. We estimate $\delta\partial_\delta$ for the scale and
the ordinary derivatives for the centre and the internal parameters.
In particular, the estimate for $\partial_{\xi_j}$ in
\eqref{eq:bare-remainder-C1} must be obtained without a factor of $\delta$.}
\begin{proof}[\textbf{Proof of Proposition~\ref{prop:bare-energy-complete}}]
	Throughout the proof we write $h_A:=Q_A-PQ_A$, which is the harmonic
	extension of $Q_A|_{\partial\Omega}$.
	We first establish the expansion \eqref{eq:bare-energy} of $J_\eps(PQ_A)$. 
 Lemma~\ref{lem:projection-expansion} and the
uniform decay of the conformal family imply
\begin{equation}\label{eq:value-projection-bound}
\begin{gathered}
 \|Q_A-PQ_A\|_\infty\le C\delta^{(N-2)/2},\qquad
 \int_\Omega|Q_A|\,\dd x\le C\delta^{(N-2)/2},\\
 \int_\Omega|f(Q_A)|\,\dd x\le C\delta^{(N-2)/2}, \qquad
 \int_\Omega|Q_A|^{p-1}\,\dd x\le C\delta^2.
\end{gathered}
\end{equation}
Since $-\Delta(PQ_A)=f(Q_A)$ and
$|F(s+t)-F(s)-f(s)t|\le C(|s|^{p-1}t^2+|t|^{p+1})$,
\begin{equation}\label{eq:value-critical-intermediate}
 J_0(PQ_A)=\frac1N\int_\Omega|Q_A|^{p+1}\,\dd x
          +\frac12\int_\Omega f(Q_A)(Q_A-PQ_A)\,\dd x+O(\delta^N).
\end{equation}
Indeed, the Taylor remainder is bounded by
$
 C\|h_A\|_\infty^2\int_\Omega |Q_A|^{p-1}\,\dd x
 +C|\Omega|\|h_A\|_\infty^{p+1}=O(\delta^N),
$
using \eqref{eq:value-projection-bound} and
$(N-2)(p+1)/2=N$.
By \eqref{E(Q)} and the decay of $W_{a,c}$ in Lemma \ref{lem:universal-compact-bounds},
$$\int_\Omega|Q_A|^{p+1}=NE(Q)+O(\delta^N).$$
On the other hand, Lemma~\ref{lem:projection-expansion} gives
\[
\begin{aligned}
 \int_\Omega f(Q_A)(Q_A-PQ_A)\,\dd x
 =\frac{\delta^{(N-2)/2}}{b_N}(\mathcal KQ)(-\Theta_c a)
         \int_\Omega f(Q_A)H(x,\xi)\,\dd x+O(\delta^{N-1}).
\end{aligned}
\]
{We record a scaling estimate that will also be used for
the derivatives. Fix $r_0>0$ such that $B_{2r_0}(\xi)\Subset\Omega$
for all admissible $\xi$. Let $B$ be either $\Omega$ or $B_{r_0}(\xi)$.
Suppose that $b$ is uniformly bounded on $B$ and uniformly Lipschitz
on $B_{r_0}(\xi)$, and that $|G(y)|\le C(1+|y|)^{-N-2}$. Then
\[
 \int_B \delta^{-(N+2)/2}G\left(\frac{x-\xi}{\delta}\right)b(x)\,\dd x
 =\delta^{(N-2)/2}\left[b(\xi)\int_{\R^N}G(y)\,\dd y+O(\delta)\right].
\]
Indeed, after setting $x=\xi+\delta y$, the error from replacing
$b(\xi+\delta y)$ by $b(\xi)$ on $|y|<r_0/\delta$ is bounded inside
the brackets by $C\delta\int_{\R^N}|y|\,|G(y)|\,\dd y$.
The remaining tail is $O(\delta^2)$ since
$\int_{|y|\ge r_0/\delta}|G(y)|\,\dd y\le C\delta^2$.
In particular, the error inside the brackets is $O(\delta^2)$
when $b$ is constant.

Taking $G=f(W_{a,c})$ and $b=H(\cdot,\xi)$ and applying
\eqref{eq:monopole} to $W_{a,c}$, we obtain
\[
 \int_\Omega f(Q_A)H(x,\xi)\,\dd x
 =\delta^{(N-2)/2}\left[
 \frac{(\mathcal KQ)(-\Theta_c a)}{b_N}\tau(\xi)+O(\delta)\right].
\]}
Hence,
\begin{equation}\label{eq:value-J0-final}
 J_0(PQ_A)=E(Q)+\beta_N\gamma_1(a,c)\tau(\xi)\delta^{N-2}
                                      +O(\delta^{N-1}).
\end{equation}
Recall that
$PQ_A=Q_A-h_A$. Hence,
\[
\begin{aligned}
	\int_\Omega (PQ_A)^2\,\dd x
	={}&
	\int_\Omega Q_A^2\,\dd x
	-2\int_\Omega Q_Ah_A\,\dd x
	+\int_\Omega h_A^2\,\dd x\\
	={}&
	\int_{\R^N}Q_A^2\,\dd x
	-\int_{\R^N\setminus\Omega}Q_A^2\,\dd x
	-2\int_\Omega Q_Ah_A\,\dd x
	+\int_\Omega h_A^2\,\dd x.
\end{aligned}
\]
Note that
$
\int_{\R^N}Q_A^2\,\dd x
=
\delta^2\int_{\R^N}W_{a,c}^2\,\dd y
=
\delta^2\gamma_2(a,c).
$
Moreover, the decay of $Q_A$ and \eqref{eq:value-projection-bound}
give
\[
\int_{\R^N\setminus\Omega}Q_A^2\,\dd x
+
\left|\int_\Omega Q_Ah_A\,\dd x\right|
+
\int_\Omega h_A^2\,\dd x
=
O(\delta^{N-2}).
\]
Consequently,
\begin{equation}\label{eq:value-L2-final}
	\int_\Omega(PQ_A)^2\,\dd x
	=
	\delta^2\gamma_2(a,c)
	+
	O(\delta^{N-2}).
\end{equation}
Combining \eqref{eq:value-J0-final} and \eqref{eq:value-L2-final}
yields \eqref{eq:bare-energy} and the estimate for $|R_\eps(A)|$
in \eqref{eq:bare-remainder-C1}.

We now prove the derivative estimates in \eqref{eq:bare-remainder-C1}.
Let $D$ denote any of $\delta\partial_\delta$,
{  $\partial_{\xi_j}$, $\partial_{a_i}$ or $\partial_{c_{kl}}$. By Lemma}~\ref{lem:universal-compact-bounds}, the ordinary derivative formulas give, with $r=|x-\xi|$,
\[
\begin{aligned}
	&|\partial_\delta Q_A|\le C\delta^{(N-4)/2}(\delta+r)^{2-N},\qquad
	|\partial_{\xi_j}Q_A|\le C\delta^{(N-2)/2}(\delta+r)^{1-N},\\
	&|\partial_{a_i} Q_A|+|\partial_{c_{kl}} Q_A|\le C\delta^{(N-2)/2}(\delta+r)^{2-N}.
\end{aligned}
\]
{Integrating these bounds over $\Omega$ gives the $L^1$
estimate below, since even $r^{1-N}$ is locally integrable in
$\R^N$. For $h_A$, we apply Lemma~\ref{lem:projection-expansion},
using the uniform bounds for $H(\cdot,\xi)$ and its derivatives
with respect to $\xi$. Thus}
\begin{equation}\label{eq:appA-basic-parameter-bounds}
 \|Dh_A\|_\infty+\|DQ_A\|_{L^1(\Omega)}\le C\delta^{(N-2)/2}.
\end{equation}
Since $-\Delta(PQ_A)=f(Q_A)$ in $\Omega$ and $PQ_A=Q_A-h_A$, we have
\begin{equation}\label{eq:appA-first-variation-corrected}
D J_0(PQ_A)
=
\int_\Omega
\bigl[f(Q_A)-f(PQ_A)\bigr]D(PQ_A)\,\dd x
	=
\int_\Omega h_A\,D[f(Q_A)]\,\dd x
+
\mathcal R_D,
\end{equation}
where
\[
\begin{aligned}
	\mathcal R_D
	={}&
	\int_\Omega
	\bigl[f(Q_A)-f(Q_A-h_A)-f'(Q_A)h_A\bigr]
	DQ_A\,\dd x
	-
	\int_\Omega
	\bigl[f(Q_A)-f(Q_A-h_A)\bigr]Dh_A\,\dd x.
\end{aligned}
\]
We claim that
\begin{equation}\label{eq:appA-variation-error}
	|\mathcal R_D|
	\leq C
	\begin{cases}
		\delta^N,
		& D=\delta\partial_\delta,\ \partial_{a_i},\ \partial_{c_{kl}},\\[1mm]
		\delta^{N-1},
		 &D=\partial_{\xi_j}.
	\end{cases}
\end{equation}
By \eqref{eq:appA-basic-parameter-bounds} and
$
|f(s)-f(s-t)|
\leq C\bigl(|s|^{p-1}|t|+|t|^p\bigr),
$
the second integral in $\mathcal R_D$ is $O(\delta^N)$.
For the first integral, if $N\geq6$, then $1<p\leq2$ and
\[
|f(s)-f(s-t)-f'(s)t|\leq C|t|^p.
\]
Thus, by \eqref{eq:appA-basic-parameter-bounds},
\[
\int_\Omega
\left|f(Q_A)-f(Q_A-h_A)-f'(Q_A)h_A\right|
|DQ_A|\,\dd x
\leq C\delta^{\frac{N-2}{2} p}\|DQ_A\|_{L^1(\Omega)}
=O(\delta^N).
\]
If $N=5$, then $p=7/3$ and
$
|f(s)-f(s-t)-f'(s)t|
\leq C\bigl(|s|^{1/3}|t|^2+|t|^{7/3}\bigr).
$
{The term involving $|h_A|^{7/3}$ contributes $O(\delta^5)$
by \eqref{eq:appA-basic-parameter-bounds}. For the other term, put
$\eta_D=1$ if $D=\partial_{\xi_j}$ and $\eta_D=0$ otherwise.
The pointwise bounds above and radial integration give
\[
 \int_\Omega |Q_A|^{1/3}|h_A|^2|DQ_A|\,\dd x
 \le C\delta^5\int_0^{\operatorname{diam}\Omega}
        \frac{r^4}{(\delta+r)^{4+\eta_D}}\,\dd r .
\]
The integral is bounded for $\eta_D=0$ and is $O(1+|\log\delta|)$
for $\eta_D=1$. Hence}
\[
\int_\Omega
\left|f(Q_A)-f(Q_A-h_A)-f'(Q_A)h_A\right|
|DQ_A|\,\dd x
\leq C
\begin{cases}
	\delta^5,
	& D=\delta\partial_\delta,\ \partial_{a_i},\ \partial_{c_{kl}},\\[1mm]
	\delta^5(1+|\log\delta|),
	& D=\partial_{\xi_j}.
\end{cases}
\]
Since $\delta^5(1+|\log\delta|)=O(\delta^4)$, we obtain
\eqref{eq:appA-variation-error}.

We next consider the scale and internal parameter derivatives.
For $D=\delta\partial_\delta,~\partial_{a_i},
~\text{or}~ \partial_{c_{kl}}$, the projection expansion in Lemma~\ref{lem:projection-expansion} and
\eqref{eq:appA-first-variation-corrected} give
\[
\begin{aligned}
	D J_0(PQ_A)
	={}&
	\frac{\delta^{(N-2)/2}}{b_N}
	(\mathcal KQ)(-\Theta_c a)
	\int_\Omega H(x,\xi)\,D[f(Q_A)]\,\dd x
	+O(\delta^{N-1}).
\end{aligned}
\]
{To justify the error and compute the leading term, put
$G=f(W_{a,c})$. Differentiating at fixed $x$ and then setting
$x=\xi+\delta y$, we obtain
\[
 D[f(Q_A)](\xi+\delta y)=\delta^{-(N+2)/2}G_D(y),
 \quad
 G_D(y)=
 \begin{cases}
 -\frac{N+2}{2}G(y)-y\cdot\nabla G(y), & D=\delta\partial_\delta,\\
 DG(y), & D=\partial_{a_i},\ \partial_{c_{kl}}.
 \end{cases}
\]
Lemma~\ref{lem:universal-compact-bounds} gives
$|G_D(y)|\le C(1+|y|)^{-N-2}$. Thus the contribution of the
projection remainder $\rho_A$ is bounded by
$C\delta^{N/2}\delta^{(N-2)/2}=C\delta^{N-1}$.
The scaling estimate above also gives}
\[
\int_\Omega H(x,\xi)\,D[f(Q_A)]\,\dd x
=
\tau(\xi)\int_\Omega D[f(Q_A)]\,\dd x
+
O(\delta^{N/2}).
\]
{For $D=\delta\partial_\delta$, integration by parts on
$\R^N$ gives $\int_{\R^N}G_D=\frac{N-2}{2}\int_{\R^N}G$, since
$R\int_{\partial B_R}|G|\,\dd S=O(R^{-2})$. Applying the constant
weight case of the scaling estimate and \eqref{eq:monopole} yields}
\[
\begin{aligned}
	\int_\Omega \delta\partial_\delta[f(Q_A)]\,\dd x
	=
	\delta^{(N-2)/2}
	\left[
	\frac{N-2}{2b_N}
	(\mathcal KQ)(-\Theta_c a)
	+O(\delta^2)
	\right].
\end{aligned}
\]
{  For $D=\partial_{a_i}$ or $\partial_{c_{kl}}$, differentiate the whole-space identity \eqref{eq:monopole} for $W_{a,c}$ under the integral sign. The bound $|D[f(W_{a,c})(y)]|\le C(1+|y|)^{-N-2}$ gives an $O(\delta^2)$ tail outside $(\Omega-\xi)/\delta$. Thus}
\[
\int_\Omega D[f(Q_A)]\,\dd x
=
\delta^{(N-2)/2}
\left[
\frac{1}{b_N}
D\bigl[(\mathcal KQ)(-\Theta_c a)\bigr]
+O(\delta^2)
\right].
\]
Consequently,
\[
\begin{aligned}
	\delta\partial_\delta J_0(PQ_A)
	&=
	(N-2)\beta_N\gamma_1(a,c)\tau(\xi)\delta^{N-2}
	+O(\delta^{N-1}),\\
	D J_0(PQ_A)
	&=
	\beta_N\tau(\xi)D\gamma_1(a,c)\delta^{N-2}
	+O(\delta^{N-1}),
	\qquad
	D=\partial_{a_i},\ \partial_{c_{kl}}.
\end{aligned}
\]

{For the centre derivatives the preceding argument would
lose a factor of $\delta^{-1}$. We instead transfer the spatial
derivative to the harmonic function $h_A$ on $B_{r_0}(\xi)$.}
Since
$
\partial_{\xi_j}f(Q_A)
=
-\partial_{x_j}f(Q_A),
$
{integration by parts on this ball gives}
\[
\begin{aligned}
	\int_\Omega h_A\,\partial_{\xi_j}f(Q_A)\,\dd x
	=
	\int_{B_{r_0}(\xi)}
	f(Q_A)\,\partial_{x_j}h_A\,\dd x
	+O(\delta^N).
\end{aligned}
\]
{Indeed, on $\overline\Omega\setminus B_{r_0}(\xi)$,
Lemmas~\ref{lem:universal-compact-bounds} and~\ref{lem:projection-expansion}
give
\[
 |h_A|\le C\delta^{(N-2)/2},\qquad
 |f(Q_A)|+|\partial_{x_j}f(Q_A)|\le C\delta^{(N+2)/2}.
\]
Thus both the boundary integral over $\partial B_{r_0}(\xi)$ and
the integral over $\Omega\setminus B_{r_0}(\xi)$ are $O(\delta^N)$.}
By Lemma~\ref{lem:projection-expansion} and the interior
gradient estimate for the harmonic remainder, we have
\[
\partial_{x_j}h_A
=
\frac{\delta^{(N-2)/2}}{b_N}
(\mathcal KQ)(-\Theta_c a)
\partial_{1,j}H(x,\xi)
+
O(\delta^{N/2}) \quad \text{uniformly in $B_{r_0}(\xi)$. }
\]
{Here $\partial_{1,j}$ denotes differentiation in the
$j$th coordinate of the first variable. We apply the scaling estimate
on $B_{r_0}(\xi)$ with $G=f(W_{a,c})$ and
$b=\partial_{1,j}H(\cdot,\xi)$. The error in the expansion of
$\partial_{x_j}h_A$ contributes at most
$C\delta^{N/2}\|f(Q_A)\|_{L^1(\Omega)}=O(\delta^{N-1})$.
Combining \eqref{eq:monopole}, \eqref{eq:appA-first-variation-corrected}
and \eqref{eq:appA-variation-error}, we obtain}
\[
\begin{aligned}
	\partial_{\xi_j}J_0(PQ_A)
	={}&
	\frac{\delta^{N-2}}{b_N^2}
	\bigl[(\mathcal KQ)(-\Theta_c a)\bigr]^2
	\partial_{1,j}H(\xi,\xi)
	+O(\delta^{N-1}).
\end{aligned}
\]
Since $\tau(\xi)=H(\xi,\xi)$ and $H$ is symmetric,
$
\partial_{\xi_j}\tau(\xi)
=
2\partial_{1,j}H(\xi,\xi).
$
Therefore,
\[
\partial_{\xi_j}J_0(PQ_A)
=
\beta_N\gamma_1(a,c)
\partial_{\xi_j}\tau(\xi)\delta^{N-2}
+
O(\delta^{N-1}).
\]

It remains to estimate the derivatives of the quadratic term
$
 \int_\Omega(PQ_A)^2\,\dd x.
$
Note that
\[
\begin{aligned}
	\int_\Omega(PQ_A)^2\,\dd x-\delta^2\gamma_2(a,c)
	\quad=
	-\int_{\R^N\setminus\Omega}Q_A^2\,\dd x
	-2\int_\Omega Q_Ah_A\,\dd x
	+\int_\Omega h_A^2\,\dd x.
\end{aligned}
\]
For each $D \in \{\delta\partial_\delta,
\partial_{\xi_j}, \partial_{a_i}, \partial_{c_{kl}}\}$, the decay of $Q_A$ and its
parameter derivatives gives
\[
\left|
D\int_{\R^N\setminus\Omega}Q_A^2\,\dd x
\right|
=
O(\delta^{N-2}).
\]
{Indeed, on $\R^N\setminus\Omega$ we have $r\ge r_0$ and
$|Q_A DQ_A|\le C\delta^{N-2}r^{4-2N}$ for all four types of derivatives.
The majorant is integrable at infinity precisely because $N>4$.}
Moreover, by the product rule and
\eqref{eq:appA-basic-parameter-bounds},
\[
\left|
D\int_\Omega Q_Ah_A\,\dd x
\right|
+
\left|
D\int_\Omega h_A^2\,\dd x
\right|
=
O(\delta^{N-2}).
\]
Consequently,
\[
D\left[
\int_\Omega(PQ_A)^2\,\dd x
-
\delta^2\gamma_2(a,c)
\right]
=
O(\delta^{N-2}).
\]
Combining this estimate with those for $J_0(PQ_A)$, we obtain
\eqref{eq:bare-remainder-C1}. This completes the proof.
\end{proof}

\Needspace{0.25\textheight}
\section{Proof of Theorem~\ref{thm:common-full-C1}}
\label{app:reduction-details-high}

{  Fix a compact parameter set $K$ in local coordinates and write
$e_\eps(A):=\widetilde J_\eps(A)-J_\eps(PQ_A)$.
By Proposition~\ref{prop:bare-energy-complete}, it suffices to prove
$\|e_\eps\|_{C^1(K)}=o(\eps^{(N-2)/(N-4)})$.}
{We use the normalized derivatives $D\in\mathscr D_A$
introduced before Proposition~\ref{prop:critical-iff-czero}. Since
$\delta=d\eps^{1/(N-4)}$ and $d$ stays in a compact subset of
$(0,\infty)$, the required error is $o(\delta^{N-2})$. For the
centre variables we must therefore prove the stronger estimate
\[
 |(\delta\partial_{\xi_i})e_\eps(A)|=o(\delta^{N-1}).
\]
We first eliminate the derivatives of the correction $\phi_A$ by
orthogonality. We then use the conformal structure of $Q_A$ to
express its parameter derivatives in terms of spatial derivatives.}

As in the proof of Lemma~\ref{lem:H1-residual}, set
$
g_A:=f(Q_A)-f(PQ_A)-\eps PQ_A.
$
We also write
\[
\mathscr N_A(h)
:=
f(PQ_A+h)-f(PQ_A)-f'(PQ_A)h,
\qquad
\mathcal N_{\eps,A}(h)=i^*\mathscr N_A(h).
\]
By Lemma~\ref{lem:H1-residual} and
Proposition~\ref{prop:nonlinear-solve},
\[
\|\mathcal E_{\eps,A}\|+\|\phi_A\|
\leq C\rho(\eps).
\]
Moreover, the projection identity gives
$
(PQ_A,\phi_A)
=
\int_\Omega f(Q_A)\phi_A\,\dd x.
$
Expanding the energy, we obtain
\[
\begin{aligned}
	e_\eps(A)
	={}&
	-(\mathcal E_{\eps,A},\phi_A)
	+\frac12\|\phi_A\|^2
	-\frac{\eps}{2}\|\phi_A\|_2^2\\
	&-\int_\Omega
	\bigl[
	F(PQ_A+\phi_A)-F(PQ_A)-f(PQ_A)\phi_A
	\bigr]\,\dd x.
\end{aligned}
\]
Since $\|PQ_A\|_{2^*}\leq C$, the Sobolev and Poincar\'e
inequalities yield
\[
\left|
\int_\Omega
\bigl[
F(PQ_A+\phi_A)-F(PQ_A)-f(PQ_A)\phi_A
\bigr]\,\dd x
\right|
\leq
C\bigl(\|\phi_A\|^2+\|\phi_A\|^{p+1}\bigr).
\]
Consequently,
\begin{equation}\label{eq:B-direct-energy-value-bound}
	\sup_A|e_\eps(A)|
	\leq C\rho(\eps)^2
	=
	o\bigl(\eps^{\frac{N-2}{N-4}}\bigr).
\end{equation}

It remains to estimate the parameter derivatives. Let
$D\in\mathscr D_A$. By the $C^1$ dependence of $PQ_A$ and
$\phi_A$ on $A$,
\[
\begin{aligned}
	De_\eps(A)
	={}&
	\bigl[
	J_\eps'(PQ_A+\phi_A)-J_\eps'(PQ_A)
	\bigr][D(PQ_A)]
	+
	J_\eps'(PQ_A+\phi_A)[D\phi_A].
\end{aligned}
\]
{  Differentiating the projection identity against a fixed test function and then taking that function to be $\phi_A$ gives}
\[
(D(PQ_A),\phi_A)
=
\int_\Omega f'(Q_A)DQ_A\,\phi_A\,\dd x.
\]
Hence, by the definitions of $g_A$ and $\mathscr N_A$,
\[
\begin{aligned}
	&\bigl[
	J_\eps'(PQ_A+\phi_A)-J_\eps'(PQ_A)
	\bigr][D(PQ_A)]
=
	\int_\Omega (Dg_A)\phi_A\,\dd x
	-
	\int_\Omega \mathscr N_A(\phi_A)D(PQ_A)\,\dd x.
\end{aligned}
\]
On the other hand, \eqref{eq:full-residual-lambda-H1} gives
\[
J_\eps'(PQ_A+\phi_A)[v]
=
\sum_{j=1}^{\ell}\lambda_j(A)(PY_{j,A},v),
\qquad v\in H_0^1(\Omega).
\]
Differentiating $(\phi_A,PY_{j,A})=0$, we obtain
$
(PY_{j,A},D\phi_A)
=
-(D(PY_{j,A}),\phi_A).
$
Therefore,
\begin{equation}\label{eq:B-direct-C1-identity}
	\begin{aligned}
		De_\eps(A)
		={}&
		\int_\Omega(Dg_A)\phi_A\,\dd x
		-
		\int_\Omega\mathscr N_A(\phi_A)D(PQ_A)\,\dd x
		-
		\sum_{j=1}^{\ell}
		\lambda_j(A)(D(PY_{j,A}),\phi_A).
	\end{aligned}
\end{equation}
{To estimate the last term, recall that
$\|\mathcal L_{\eps,A}\|$ is uniformly bounded by the Sobolev
inequality and the uniform $L^{2^*}$ bound on $PQ_A$.
By \eqref{eq:projected-frame-independent},
\eqref{eq:full-residual-lambda-H1} and
\eqref{eq:nonlinear-Lipschitz-corrected}, we have
\[
 \tfrac12|\lambda(A)|
 \le \Big\|\sum_{j=1}^{\ell}\lambda_j(A)PY_{j,A}\Big\|
 \le C\bigl(\|\phi_A\|+\|\mathcal E_{\eps,A}\|
                +\|\phi_A\|^{1+\sigma}\bigr)
 \le C\rho(\eps),
 \qquad \sigma=\min\{1,p-1\}.
\]}
Moreover, \eqref{eq:jacobi-parameter-bound} gives
$
\|D(PY_{j,A})\|\leq C.
$
It follows that
\begin{equation}\label{eq:B-direct-kernel-bound}
	\left|
	\sum_{j=1}^{\ell}
	\lambda_j(A)(D(PY_{j,A}),\phi_A)
	\right|
	\leq C\rho(\eps)^2.
\end{equation}
{The two integrals in \eqref{eq:B-direct-C1-identity}
require more care. For $N\ge7$, the estimate
$|\mathscr N_A(\phi_A)|\le C|\phi_A|^p$ and the uniform bound on
$\|D(PQ_A)\|_{2^*}$ give only
\[
 \left|\int_\Omega\mathscr N_A(\phi_A)D(PQ_A)\,\dd x\right|
 \le C\rho(\eps)^p
 =O\bigl(\delta^{(N+2)^2/(2(N-2))}\bigr).
\]
The exponent equals $N-1$ for $N=10$ and is smaller than $N-1$
for $N>10$. To obtain the required little-$o$ estimate, we will
integrate by parts using the vector fields in the next lemma.}

\begin{lemma}
\label{lem:B-conformal-generators-revised}
Let $N\ge5$, $y=(x-\xi)/\delta$ and
$\mathcal C_b(y)=2(b\cdot y)y-|y|^2b$ for $b\in\R^N$.
{For each rotation coordinate, let} $B_{kl}=\Theta_c^{-1}\partial_{c_{kl}}\Theta_c$.
For $D\in\mathscr D_A$, define
\begin{equation}\label{eq:B-explicit-generators}
 X_D(x)=\delta V_D(y),\quad
 V_D(y)=\begin{cases}
 -y,&D=d\partial_d,\\
 -e_i,&D=\delta\partial_{\xi_i},\\
 \mathcal C_{e_i}(y),&D=\partial_{a_i},\\
 B_{kl}y+\mathcal C_{B_{kl}a}(y),&D=\partial_{c_{kl}},
 \end{cases}
 \quad \sigma_D=\frac{N-2}{2N}\operatorname{div}X_D.
\end{equation}
Then
\begin{equation}\label{eq:B-conformal-compact-generator}
 DQ_A=X_D\cdot\nabla Q_A+\sigma_DQ_A.
\end{equation}
In particular, $D(PQ_A)=X_D\cdot\nabla PQ_A+\sigma_DPQ_A+b_D$, where
\[
 b_D=X_D\cdot\nabla(Q_A-PQ_A)+\sigma_D(Q_A-PQ_A)-D(Q_A-PQ_A).
\]
Writing $r=|x-\xi|$, we have
\begin{equation}\label{eq:B-projection-defect-bound}
 |b_D(x)|\le C\delta^{(N-4)/2}(\delta+r),\quad
 \|b_D\|_\infty\le C\delta^{(N-4)/2},\quad \|D(PQ_A)\|_2\le C\delta,
\end{equation}
\begin{equation}\label{eq:B-conformal-compact-norms}
\begin{aligned}
 &\|X_D(f(Q_A)-f(PQ_A))\|_2
 +\|(\operatorname{div}X_D)(f(Q_A)-f(PQ_A))\|_{q_*}\\
 &\quad+\|\sigma_D(f(Q_A)-f(PQ_A))\|_{q_*}
 +\|f'(PQ_A)b_D\|_{q_*}\le C\delta^{N/2},
\end{aligned}
\end{equation}
\begin{equation}\label{eq:B-nonlinear-weighted-bounds}
 \|\,|PQ_A|^{p-1}X_D\|_N
 +\|(\operatorname{div}X_D)|PQ_A|^{p-1}\|_{N/2}
 +\|\sigma_D|PQ_A|^{p-1}\|_{N/2}\le C.
\end{equation}
\end{lemma}

\begin{proof}
From $Q_A(x)=\delta^{-(N-2)/2}W_{a,c}(y)$ and $d\partial_d=\delta\partial_\delta$,
direct differentiation gives
\[
\begin{aligned}
 d\partial_d Q_A=-(x-\xi)\cdot\nabla Q_A-\frac{N-2}{2}Q_A,\qquad
 \delta\partial_{\xi_i}Q_A=-\delta\partial_{x_i}Q_A.
\end{aligned}
\]
Since $\operatorname{div}_x(-(x-\xi))=-N$ and
$\operatorname{div}_x(-\delta e_i)=0$, these are precisely
\eqref{eq:B-conformal-compact-generator} for dilation and translation.

For the internal parameters, write, for $y\ne0$,
\[
 \iota(y)=\frac{y}{|y|^2},\qquad
 z=\Theta_c(\iota(y)-a),\qquad W_{a,c}(y)=|y|^{2-N}(\mathcal KQ)(z).
\]
Differentiating $\Theta_c^T\Theta_c=I$ gives $B_{kl}^T=-B_{kl}$.
For any skew-symmetric matrix $B$ and constant vector $b$, put
$V=By+\mathcal C_b(y)$. Using $y\cdot By=0$, $\operatorname{tr}B=0$ and
$D_y\iota(y)v=|y|^{-2}v-2|y|^{-4}(y\cdot v)y$, we obtain
\[
\begin{aligned}
 (D_y\iota)V=B\iota(y)-b, \qquad
 V\cdot\nabla_y|y|^{2-N}=-(N-2)(b\cdot y)|y|^{2-N},\qquad
 \operatorname{div}_y V=2N(b\cdot y).
\end{aligned}
\]
For $\theta=a_i$, take $(B,b)=(0,e_i)$; for $\theta=c_{kl}$, take
$(B,b)=(B_{kl},B_{kl}a)$. In the two cases, respectively,
\[
 (D_yz)V=-\Theta_ce_i=\partial_{a_i}z,\qquad
 (D_yz)V=\Theta_cB_{kl}(\iota(y)-a)=\partial_{c_{kl}}z.
\]
Thus in either case the product and chain rules yield
\[
\begin{aligned}
 V\cdot\nabla_y W_{a,c}
 &=-(N-2)(b\cdot y)W_{a,c}
   +|y|^{2-N}\nabla(\mathcal KQ)(z)\cdot\big[(D_yz)V\big]\\
 &=-(N-2)(b\cdot y)W_{a,c}+\partial_\theta W_{a,c}.
\end{aligned}
\]
Consequently,
\[
 \partial_\theta W_{a,c}=V\cdot\nabla_y W_{a,c}
       +\frac{N-2}{2N}(\operatorname{div}_y V)W_{a,c}.
\]
The identity extends to $y=0$ by regularity of $W_{a,c}$ and its
parameter derivatives. Since $X_D=\delta V_D$,
$\nabla_xQ_A=\delta^{-N/2}\nabla_yW_{a,c}$ and
$\operatorname{div}_x X_D=\operatorname{div}_y V_D$, rescaling proves
\eqref{eq:B-conformal-compact-generator} also in the internal directions.
Writing $PQ_A=Q_A-(Q_A-PQ_A)$ gives the projected identity and the
stated expression for $b_D$.

We next establish
\eqref{eq:B-projection-defect-bound}--%
\eqref{eq:B-nonlinear-weighted-bounds}.
Recall that $h_A=Q_A-PQ_A$ and set $r=|x-\xi|$.
{Here $D$ acts at fixed $x$. In particular, even for
$D=\delta\partial_{\xi_i}$ the factor $\delta$ is independent of
$x$, so $D$ commutes with the spatial Laplacian.}
The functions $h_A$ and $Dh_A$ are harmonic in $\Omega$, with
boundary values $Q_A$ and $DQ_A$, respectively. Since $\xi$
stays in a compact subset of $\Omega$, the decay estimates for
$Q_A$ and its parameter derivatives give
\[
\|Q_A\|_{C^{1,\alpha}(\partial\Omega)}
+
\|DQ_A\|_{L^\infty(\partial\Omega)}
\leq C\delta^{(N-2)/2}
\]
for some $0<\alpha<1$. The boundary estimate for harmonic
functions and the maximum principle therefore yield
\begin{equation}\label{eq:B-direct-harmonic-derivative}
	\|h_A\|_{C^1(\overline\Omega)}
	+
	\|Dh_A\|_\infty
	\leq C\delta^{(N-2)/2}.
\end{equation}
The vector fields in \eqref{eq:B-explicit-generators} satisfy
\[
|X_D|\leq C\delta^{-1}(\delta+r)^2,
\qquad
|\operatorname{div}X_D|+|\sigma_D|
\leq C\delta^{-1}(\delta+r).
\]
Thus, by the definition of $b_D$ and
\eqref{eq:B-direct-harmonic-derivative},
\[
\begin{aligned}
	|b_D(x)|
	&\leq
	C\delta^{(N-4)/2}
	\bigl[(\delta+r)^2+(\delta+r)+\delta\bigr]
	\leq C\delta^{(N-4)/2}(\delta+r).
\end{aligned}
\]
In particular,
\[
\|b_D\|_\infty\leq C\delta^{(N-4)/2}.
\]
Moreover, the decay of the normalized parameter derivatives
and the change of variables $y=(x-\xi)/\delta$ give
\[
\|DQ_A\|_2^2
\leq
C\delta^2
\int_{\R^N}(1+|y|)^{2(2-N)}\,\dd y
\leq C\delta^2,
\]
where the integral is finite because $N>4$. Since
$D(PQ_A)=DQ_A-Dh_A$,
\eqref{eq:B-direct-harmonic-derivative} implies
\[
\|D(PQ_A)\|_2
\leq \|DQ_A\|_2+\|Dh_A\|_2
\leq C\delta.
\]
This proves \eqref{eq:B-projection-defect-bound}.

We next use the decay estimate
\[
|Q_A(x)|+|PQ_A(x)|
\leq C\delta^{(N-2)/2}(\delta+r)^{2-N}.
\]
By the mean value theorem and
$(N-2)(p-1)/2=2$, we have
\[
|f(Q_A)-f(PQ_A)|
\leq C\delta^{(N+2)/2}(\delta+r)^{-4},
\qquad
|PQ_A|^{p-1}
\leq C\delta^2(\delta+r)^{-4}.
\]
Combining these estimates with the bounds for $X_D$, $\sigma_D$
and $b_D$, we obtain
\[
|X_D|\,|f(Q_A)-f(PQ_A)|
\leq C\delta^{N/2}(\delta+r)^{-2}
\]
and
\[
\begin{aligned}
	&|\operatorname{div}X_D|\,
	|f(Q_A)-f(PQ_A)|
	+|\sigma_D|\,|f(Q_A)-f(PQ_A)|
	+|f'(PQ_A)b_D|
	\leq
	C\delta^{N/2}(\delta+r)^{-3}.
\end{aligned}
\]
Since $N>4$ and $3q_*<N$,
\[
\|(\delta+r)^{-2}\|_{L^2(\Omega)}
+
\|(\delta+r)^{-3}\|_{L^{q_*}(\Omega)}
\leq C.
\]
These estimates prove \eqref{eq:B-conformal-compact-norms}.

Finally, with $y=(x-\xi)/\delta$, the preceding pointwise
estimates give
\[
|PQ_A|^{p-1}|X_D|
\leq C\delta^{-1}(1+|y|)^{-2}, \quad
|PQ_A|^{p-1}
\bigl(|\operatorname{div}X_D|+|\sigma_D|\bigr)
\leq C\delta^{-2}(1+|y|)^{-3}.
\]
Consequently, the change of variables $x=\xi+\delta y$ yields
\[
\||PQ_A|^{p-1}X_D\|_N^N
\leq
C\int_{\R^N}(1+|y|)^{-2N}\,\dd y
\leq C
\]
and
\[
\begin{aligned}
	&\||PQ_A|^{p-1}\operatorname{div}X_D\|_{N/2}^{N/2}
	+
	\||PQ_A|^{p-1}\sigma_D\|_{N/2}^{N/2}
\leq
	C\int_{\R^N}(1+|y|)^{-3N/2}\,\dd y
	\leq C.
\end{aligned}
\]
This proves \eqref{eq:B-nonlinear-weighted-bounds}.
\end{proof}

\begin{lemma}

Let $N\ge5$. For $D\in\mathscr D_A$ and $\phi\in H_0^1(\Omega)$,
\begin{equation}\label{eq:B-conformal-lemma-claims}
 \left|\int_\Omega(Dg_A)\phi\,\dd x\right|
 \le C(\delta^{N/2}+\eps\delta)\|\phi\|.
\end{equation}
If $N\ge7$, then
\begin{equation}\label{eq:B-conformal-lemma-nonlinear}
 \left|\int_\Omega\mathscr N_A(\phi)D(PQ_A)\,\dd x\right|
 \le C(\|\phi\|^2+\delta^{(N-4)/2}\|\phi\|^p).
\end{equation}
\end{lemma}

\begin{proof}
We first prove \eqref{eq:B-conformal-lemma-claims}. By
Lemma~\ref{lem:B-conformal-generators-revised} and the identity
$f'(s)s=pf(s)$, we have
\[
\begin{aligned}
	Dg_A
	={}&
	X_D\cdot\nabla\bigl(f(Q_A)-f(PQ_A)\bigr)
	+p\sigma_D\bigl(f(Q_A)-f(PQ_A)\bigr)
	-f'(PQ_A)b_D-\eps D(PQ_A).
\end{aligned}
\]
Since $\operatorname{div}X_D=(p+1)\sigma_D$, integration by
parts gives, for $\phi\in C_c^\infty(\Omega)$,
\[
\begin{aligned}
	\int_\Omega(Dg_A)\phi\,\dd x
	={}&
	-\int_\Omega
	\bigl(f(Q_A)-f(PQ_A)\bigr)
	\bigl(X_D\cdot\nabla\phi+\sigma_D\phi\bigr)\,\dd x\\
	&-\int_\Omega f'(PQ_A)b_D\phi\,\dd x
	-\eps\int_\Omega D(PQ_A)\phi\,\dd x.
\end{aligned}
\]
By H\"older's and the Sobolev and Poincar\'e inequalities,
\[
\begin{aligned}
	\left|\int_\Omega(Dg_A)\phi\,\dd x\right|
	\leq C\bigl(
	&\|X_D(f(Q_A)-f(PQ_A))\|_2
	+\|\sigma_D(f(Q_A)-f(PQ_A))\|_{q_*}\\
	&+\|f'(PQ_A)b_D\|_{q_*}
	+\eps\|D(PQ_A)\|_2
	\bigr)\|\phi\|.
\end{aligned}
\]
Estimates \eqref{eq:B-conformal-compact-norms} and
\eqref{eq:B-projection-defect-bound} therefore yield
\[
\left|\int_\Omega(Dg_A)\phi\,\dd x\right|
\leq C(\delta^{N/2}+\eps\delta)\|\phi\|.
\]
For fixed $A$, we have $Dg_A\in L^{q_*}(\Omega)$. The estimate
extends to every $\phi\in H_0^1(\Omega)$ by density.

{Assume now that $N\ge7$, so that $1<p<2$. Since
$f'$ is globally $(p-1)$-H\"older continuous, writing
\[
 f(s+h)-f(s)-f(h)
 =h\int_0^1\bigl[f'(s+th)-f'(th)\bigr]\,\dd t
\]
gives the first of the following bounds. Subtracting $f'(s)$
instead of $f'(th)$ in the integral gives the second one:
\[
 |f(s+h)-f(s)-f(h)|\le C|s|^{p-1}|h|,\qquad
 |f(s+h)-f(s)-f'(s)h|\le C|h|^p.
\]
We use the first bound after integration by parts and the second
only for the term containing $b_D$. Indeed, by
Lemma~\ref{lem:B-conformal-generators-revised},}
\[
\begin{aligned}
	\int_\Omega\mathscr N_A(\phi)D(PQ_A)\,\dd x
	={}\int_\Omega\mathscr N_A(\phi)
	(X_D\cdot\nabla PQ_A+\sigma_D PQ_A)\,\dd x
	+\int_\Omega\mathscr N_A(\phi)b_D\,\dd x.
\end{aligned}
\]
To transfer the spatial derivative from $PQ_A$ to $\phi$ by
integration by parts, take $\phi\in C_c^\infty(\Omega)$ and introduce
the primitive
\[
\begin{aligned}
	\Psi(s,h):=\int_0^s[f(t+h)-f(t)-f'(t)h]\,\dd t
	=F(s+h)-F(s)-f(s)h-F(h).
\end{aligned}
\]
Then
\[
\begin{aligned}
	\partial_s\Psi(s,h)=f(s+h)-f(s)-f'(s)h, \qquad
	\partial_h\Psi(s,h)=f(s+h)-f(s)-f(h).
\end{aligned}
\]
Set
\[
\Psi_{A,\phi}(x):=\Psi(PQ_A(x),\phi(x)).
\]
Since $\Psi(s,0)=0$, we have $\Psi_{A,\phi}\in C_c^1(\Omega)$.
The chain rule yields
\[
\begin{aligned}
	\nabla\Psi_{A,\phi}
	={}&\mathscr N_A(\phi)\nabla PQ_A
	+[f(PQ_A+\phi)-f(PQ_A)-f(\phi)]\nabla\phi.
\end{aligned}
\]
Integration by parts gives
\[
\begin{aligned}
	&\int_\Omega\mathscr N_A(\phi)X_D\cdot\nabla PQ_A\,\dd x\\
	&\qquad=-\int_\Omega[f(PQ_A+\phi)-f(PQ_A)-f(\phi)]
	X_D\cdot\nabla\phi\,\dd x
	-\int_\Omega\Psi_{A,\phi}\operatorname{div}X_D\,\dd x.
\end{aligned}
\]
Since $\Psi$ is positively homogeneous of degree $p+1$,
Euler's identity gives
\[
\begin{aligned}
	(p+1)\Psi_{A,\phi}
	={}PQ_A\mathscr N_A(\phi)+\phi[f(PQ_A+\phi)-f(PQ_A)-f(\phi)].
\end{aligned}
\]
{Since $\operatorname{div}X_D=(p+1)\sigma_D$, the term
$-\sigma_D PQ_A\mathscr N_A(\phi)$ arising from Euler's identity
cancels the term $+\sigma_D PQ_A\mathscr N_A(\phi)$ in the projected
conformal identity. This cancellation leaves}
\[
\begin{aligned}
	&\int_\Omega\mathscr N_A(\phi)D(PQ_A)\,\dd x\\
	&\qquad=-\int_\Omega[f(PQ_A+\phi)-f(PQ_A)-f(\phi)]
	(X_D\cdot\nabla\phi+\sigma_D\phi)\,\dd x
	+\int_\Omega\mathscr N_A(\phi)b_D\,\dd x.
\end{aligned}
\]
By the first scalar inequality and \eqref{eq:B-nonlinear-weighted-bounds},
the first integral on the right is bounded by
\[
C\|\,|PQ_A|^{p-1}X_D\|_N\|\phi\|_{2^*}\|\nabla\phi\|_2
+C\|\sigma_D|PQ_A|^{p-1}\|_{N/2}\|\phi\|_{2^*}^2
\le C\|\phi\|^2.
\]
Moreover, since $1<p<2$, we have
$
|\mathscr N_A(\phi)|
\leq C|\phi|^p.
$
Using \eqref{eq:B-projection-defect-bound}, the boundedness of
$\Omega$, and the Sobolev inequality, we obtain
\[
\begin{aligned}
	\left|\int_\Omega \mathscr N_A(\phi)b_D\,\dd x\right|
	\leq C\delta^{\frac{N-4}{2}}
	\int_\Omega |\phi|^p\,\dd x
	\leq C\delta^{\frac{N-4}{2}}
	\|\phi\|_{L^{2^*}(\Omega)}^p
	\leq C\delta^{\frac{N-4}{2}}\|\phi\|^p.
\end{aligned}
\]
Combining the above estimates proves
\eqref{eq:B-conformal-lemma-nonlinear} for
$\phi\in C_c^\infty(\Omega)$. Since
$\mathscr N_A:H_0^1(\Omega)\to L^{q_*}(\Omega)$ is continuous
and $D(PQ_A)\in L^{2^*}(\Omega)$, the result extends to every
$\phi\in H_0^1(\Omega)$ by density.
\end{proof}

\begin{proof}[\textbf{Completion of the proof of Theorem~\ref{thm:common-full-C1}}]
	Let $D\in\mathscr D_A$. By the derivative identity
	\eqref{eq:B-direct-C1-identity}, {the estimate for the term involving $\lambda(A)$ in}
	\eqref{eq:B-direct-kernel-bound}, and
	\eqref{eq:B-conformal-lemma-claims}, we have
	\[
	\begin{aligned}
		|De_\eps(A)|
		\leq{}&
		C\bigl[
		(\delta^{N/2}+\eps\delta)\rho(\eps)
		+\rho(\eps)^2
		\bigr]
		+
		\left|
		\int_\Omega
		\mathscr N_A(\phi_A)D(PQ_A)\,\dd x
		\right|.
	\end{aligned}
	\]	
	For $N=5,6$, the uniform bound
	$\|D(PQ_A)\|\leq C$ and
	\eqref{eq:nonlinear-Lipschitz-corrected} give
	\[
	\left|
	\int_\Omega
	\mathscr N_A(\phi_A)D(PQ_A)\,\dd x
	\right|
	\leq C\rho(\eps)^2.
	\]
	For $N\geq7$, \eqref{eq:B-conformal-lemma-nonlinear} yields
	\[
	\left|
	\int_\Omega
	\mathscr N_A(\phi_A)D(PQ_A)\,\dd x
	\right|
	\leq C\bigl[
	\rho(\eps)^2
	+
	\delta^{(N-4)/2}\rho(\eps)^p
	\bigr].
	\]
	Consequently,
	\begin{equation}\label{eq:B-direct-highdim-summary}
		|De_\eps(A)|
		\leq C\bigl[
		(\delta^{N/2}+\eps\delta)\rho(\eps)
		+\rho(\eps)^2
		+\delta^{(N-4)/2}\rho(\eps)^p
		\bigr]
	\end{equation}
	when $N\geq7$, while the same estimate without the last term
	holds for $N=5,6$.	
	{For $N\ge7$, we have $\eps\delta=O(\delta^{N/2})$
and $\rho(\eps)\asymp\delta^{(N+2)/2}$. The exponent in the last
term of \eqref{eq:B-direct-highdim-summary} is
\[
 \frac{N-4}{2}+\frac{p(N+2)}2
 =N+1+\frac{8}{N-2}.
\]
Thus this term is $o(\delta^{N+1})$. For $N=5$ and $N=6$,
\eqref{eq:residual} gives $\rho(\eps)\asymp\delta^{5/2}$ and
$\rho(\eps)\asymp\delta^4(1+|\log\delta|)^{2/3}$, respectively.
Substituting these bounds and $\eps\asymp\delta^{N-4}$, we obtain}
	\[
	|De_\eps(A)|
	\leq C
	\begin{cases}
		\delta^{9/2},
		& N=5,\\[1mm]
		\delta^7(1+|\log\delta|)^{2/3},
		& N=6,\\[1mm]
		\delta^{N+1},
		& N\geq7.
	\end{cases}
	\]
{In each case the right-hand side is $o(\delta^{N-1})$
uniformly on $K$. Dividing by $\delta$ for $D=\delta\partial_{\xi_i}$
therefore gives $|\partial_{\xi_i}e_\eps|=o(\delta^{N-2})$.
For $D=d\partial_d$ we divide by $d$, which is bounded away from
zero, and the internal derivatives need no rescaling. Hence
\[
 \sup_{A\in K}|\partial_\alpha e_\eps(A)|
 =o\bigl(\eps^{(N-2)/(N-4)}\bigr)
\]
for every coordinate $\alpha$.}
	Together with \eqref{eq:B-direct-energy-value-bound}, this
	proves the required $C^1$ comparison. The conclusion now
	follows from Proposition~\ref{prop:bare-energy-complete}.
	The same expansion holds on compact subsets of any fixed smooth
	admissible parameter family by the chain rule.
\end{proof}

\section*{Acknowledgments}
A. Pistoia acknowledges support from the INdAM--GNAMPA project.  W. Wang 
is supported by the Program of China Scholarship Council (Grant:202606770045).

\section*{AI declaration}
The authors used artificial intelligence tools to assist with some calculations and to draft and
edit selected parts of the manuscript. All original research ideas and
scientific contributions are entirely those of the authors, who take
full responsibility for the mathematical arguments and the content
of this work.

% Bibliography embedded for standalone compilation; original citation keys retained.

\end{document}